\documentclass[11pt,reqno]{amsart}
\usepackage[bottom=3.5cm]{geometry}
\usepackage{microtype}
\usepackage{amsmath,amssymb,mathtools}
\usepackage{enumitem}
\setlist[enumerate,1]{label=(\arabic*),ref=\arabic*,font=\normalfont,
  leftmargin=*,labelsep=.55em,topsep=3pt plus 1pt,itemsep=2pt plus 1pt,
  parsep=0pt,partopsep=0pt}
\usepackage{tikz}
\usetikzlibrary{arrows.meta,positioning,calc}
\usepackage[font={scriptsize}]{caption}
\usepackage{aliascnt}
\usepackage[colorlinks=true,linkcolor=blue!45!black,citecolor=blue!45!black,urlcolor=blue!45!black]{hyperref}
\usepackage{cleveref}
\crefname{equation}{}{}
\Crefname{equation}{}{}
\hypersetup{pdftitle={Sharp diffusivity bounds for random walk on dynamical percolation in high dimensions},
 pdfauthor={Junchi Zuo and Yuval Peres},
 pdfsubject={Critical dynamical percolation and diffusivity in dimensions at least eleven},
 pdfkeywords={dynamical percolation, diffusivity, critical exponent, high dimensions}}
\numberwithin{equation}{section}
\newtheorem{theorem}{Theorem}[section]
\newaliascnt{proposition}{theorem}
\newtheorem{proposition}[proposition]{Proposition}
\aliascntresetthe{proposition}

\Crefname{proposition}{Proposition}{Propositions}
\newaliascnt{lemma}{theorem}
\newtheorem{lemma}[lemma]{Lemma}
\aliascntresetthe{lemma}
\Crefname{lemma}{Lemma}{Lemmas}
\newaliascnt{corollary}{theorem}

\aliascntresetthe{corollary}
\Crefname{corollary}{Corollary}{Corollaries}
\theoremstyle{definition}
\newaliascnt{remark}{theorem}
\newtheorem{remark}[remark]{Remark}
\newtheorem*{remark*}{Remark}
\aliascntresetthe{remark}
\Crefname{remark}{Remark}{Remarks}
\newaliascnt{definition}{theorem}
\newtheorem{definition}[definition]{Definition}
\newtheorem*{definition*}{Definition}
\newtheorem*{notations}{Notations}
\aliascntresetthe{definition}
\Crefname{definition}{Definition}{Definitions}
\newcommand{\Z}{\mathbb Z}
\newcommand{\R}{\mathbb R}
\newcommand{\E}{\mathbb E}
\newcommand{\Pp}{\mathbb P}
\newcommand{\ind}{\mathbf 1}
\newcommand{\pc}{p_{\mathrm c}}
\newcommand{\Ed}{E(\Z^d)}
\newcommand{\cA}{\mathcal{A}}
\newcommand{\cB}{\mathcal{B}}
\newcommand{\cC}{\mathcal{C}}
\newcommand{\plusminus}{\pm}
\newcommand{\dd}{\,\mathrm d}
\DeclareMathOperator{\Var}{Var}
\DeclareMathOperator{\Cov}{Cov}
\DeclareMathOperator{\dist}{dist}
\DeclareMathOperator{\diam}{diam}
\DeclareMathOperator{\rad}{rad}
\makeatletter
\def\@settitle{\begin{center}\baselineskip14\p@\relax
  \normalfont\LARGE\bfseries\@title\end{center}}
\def\@setauthors{\begingroup
  \author@andify\authors
  \begin{center}\vspace{5pt}\normalfont\large\scshape\authors\end{center}
  \endgroup}

\makeatother

\title[Sharp diffusivity bounds for dynamical percolation]{Sharp diffusivity bounds for random walk on dynamical percolation in high dimensions}
\author[J.~Zuo]{Junchi Zuo}
\address{Qiuzhen College, Tsinghua University, Beijing, China.}
\email{\href{mailto:zuojc21@mails.tsinghua.edu.cn}{zuojc21@mails.tsinghua.edu.cn}}
\author[Y.~Peres]{Yuval Peres}
\address{Beijing Institute of Math. Sciences and Applications (BIMSA), Huairou district, Beijing, China.}
\email{\href{mailto:yperes@gmail.com}{yperes@gmail.com}}
\date{}
\allowdisplaybreaks
\begin{document}
\begin{abstract}
We study random walk on dynamical bond percolation on $\Z^d$,
$d\ge11$, in which each edge is refreshed at rate $\mu$ and is then
open with probability $p$. We obtain matching upper and lower bounds
on the diffusion constant $\sigma^2(d,p,\mu)$ of the limiting Brownian
motion, uniformly in $p\in(0,1]$ and $\mu>0$. In particular,
$\sigma^2(d,\pc,\mu)$ is of order $\mu^{3/4}$ as $\mu\downarrow0$,
which sharpens the bounds of Gu, Jiang, Peres, Shi, Wu, and Yang,
and the critical window in $p$ has width of order $\mu^{1/4}$.
We also show, in every dimension, that $\sigma^2(d,p,\mu)/p$ is
increasing in $p$ and that, for $p<1$, $\sigma^2(d,p,\mu)$ is
increasing and concave in $\mu$; this answers a question of Peres,
Stauffer, and Steif.
\end{abstract}
\maketitle
\setcounter{tocdepth}{2}
\begingroup
\let\OriginalCref\Cref
\renewcommand{\Cref}[1]{\OriginalCref*{#1}}
\tableofcontents
\endgroup
\clearpage

\section{Introduction}

Fix an integer $d\ge1$, a probability $p\in(0,1]$ and a refresh rate
$\mu>0$. Write $\|x\|_1:=\sum_{i=1}^d|x_i|$ and
$\Ed:=\{\{x,y\}:x,y\in\Z^d,\ \|x-y\|_1=1\}$.
On the nearest-neighbor graph $G:=(\Z^d,\Ed)$, consider the dynamical
bond percolation model introduced by H\"aggstr\"om, Peres, and
Steif~\cite{HPS}.
Initially, each edge is open independently with probability $p$.
Each edge has an independent rate-$\mu$ Poisson clock. Whenever its
clock rings, the edge is independently resampled, open with probability
$p$ and closed otherwise.

Given the environment, let $(X_t)_{t\ge0}$ be the continuous-time
random walk on $G$ with $X_0=0$ that jumps across each open edge
incident to its current vertex at rate $1/(2d)$. Equivalently, at each
ring of an independent rate-one Poisson clock, the walk chooses one
of its $2d$ neighbors uniformly at random and moves there if the
connecting edge is open. Otherwise it stays at its current vertex.

Write $X_{t,i}:=(X_t)_i$ for the $i$th coordinate of $X_t$.
Let $\Pp$ and $\E$ denote probability and expectation under the joint
law of the environment and the walk. We define the
{\bf diffusion constant} by
\begin{equation}\label{eq:diffusion-constant}
 \sigma^2(d,p,\mu)
 :=\lim_{t\rightarrow\infty}\frac{1}{t}\,\E\bigl[X_{t,1}^2\bigr].
\end{equation}

\subsection{Background and main results}

Peres, Stauffer, and Steif~\cite{PSS} studied random walk
on this evolving graph and proved that it has a nondegenerate Brownian
limit for fixed $p\in(0,1)$ and $\mu>0$. How does the geometry of the
open clusters influence the diffusion constant as $\mu\downarrow0$?

For independent bond percolation on $\Z^d$, write
$\Pp_p:=\operatorname{Ber}(p)^{\otimes\Ed}$. The critical probability is
\[
 \pc:=\inf\{p\in[0,1]:\Pp_p(0\text{ belongs to an infinite open cluster})>0\}.
\]
For $p<\pc$, the walk starts in a finite cluster and can leave it only
after a boundary edge opens. For $p>\pc$, the origin belongs to an
infinite cluster with positive probability, so the walk can travel
arbitrarily far even in a frozen environment. In the static model,
Gu, Hutchcroft, and Li~\cite[Theorem~1.1]{GHL} showed that for $d\ge11$
the diffusion constant of the walk on the infinite cluster is of order
$(p-\pc)^2$ as $p\downarrow\pc$. (They assume $d\ge9$ and that
$|x|^{d-2}\Pp_{\pc}(0\leftrightarrow x)$ converges to a positive
constant as $|x|\to\infty$, which is known for $d\ge11$~\cite[Theorem~1.4]{FH}.)

In the dynamical model, the diffusion constant is of order $\mu$ for
fixed $p<\pc$~\cite{PSS}. Gu, Jiang, Peres, Shi, Wu, and
Yang~\cite[Theorems~1.4 and~1.5]{GJPSWY} showed that, as
$\mu\downarrow0$, it tends to zero at $\pc$ when $d\ge11$ and stays
bounded away from zero for each fixed $p>\pc$ when $d\ge2$.

In this subsection $\lesssim$, $\gtrsim$ and $\asymp$ denote upper, lower and
two-sided bounds up to constants {\bf depending only on $d$}. A subscript
$p$ allows the constants to depend on $p$ as well.
For $d\ge11$ and fixed $p$, the estimates summarized
in~\cite[(1.6), (1.7), (1.9)]{GJPSWY} give the following bounds
in our normalization (see \Cref{rem:normalization}) as $\mu\downarrow0$.
\begin{equation}\label{eq:previous-bounds}
 \begin{aligned}
 \sigma^2(d,p,\mu)&\asymp_p\mu &&(p<\pc),\\
 \mu\ \lesssim\ \sigma^2(d,\pc,\mu)&\lesssim\mu^{1/2}\log(1/\mu)
      &&(p=\pc),\\
 \sigma^2(d,p,\mu)&\asymp_p 1 &&(p>\pc).
 \end{aligned}
\end{equation}
Thus \eqref{eq:previous-bounds} separates the critical and supercritical
regimes, but still allows the same order $\mu$ at and below $\pc$.
Moreover, the dependence of the constants on $p$ leaves open how the
transition occurs as $p$ approaches $\pc$. Our main result sharpens
both critical bounds to order $\mu^{3/4}$ and gives matching bounds
uniformly in $p$ and $\mu$, identifying a critical window of width
$\mu^{1/4}$.

\begin{theorem}[Sharp bounds for the diffusion constant]\label{thm:main}
Let $d\ge11$. The following bounds hold uniformly for
$0<p\le1$ and $\mu>0$, with constants depending only on $d$.
\begin{equation}\label{eq:main-bounds}
 \sigma^2(d,p,\mu)\asymp
 \begin{cases}
 \displaystyle\frac{p\mu}{\pc-p}, & p<\pc-\mu^{1/4},\\[6pt]
 \min\{p,\mu^{3/4}\}, & p\in[\pc-\mu^{1/4},\,\pc+\mu^{1/4}],\\[3pt]
 (p-\pc)^3, & p>\pc+\mu^{1/4}.
 \end{cases}
\end{equation}
\end{theorem}

In particular, write $p=\pc+a\mu^{1/4}$. There is $c>0$ depending
only on $d$ such that
\[
 \sigma^2(d,p,\mu)\asymp\mu^{3/4}\,\frac{\max\{1,a\}^3}{\max\{1,-a\}}
 \qquad\text{for }0<\mu<c\text{ and }\pc/2\le p\le1.
\]
Thus $\sigma^2(d,p,\mu)/\sigma^2(d,\pc,\mu)$ is bounded above and
below if and only if $|p-\pc|=O(\mu^{1/4})$; this is the sense in
which the critical window has width $\mu^{1/4}$. For $p>\pc$ the
exponent $3$ in~\eqref{eq:main-bounds} exceeds the exponent $2$ in the
static result above; \Cref{rem:static-limit} explains the difference.

To pass from the critical window $p\in[\pc-\mu^{1/4},\,\pc+\mu^{1/4}]$
to the two outer regimes in \Cref{thm:main}, we compare diffusion
constants at different values of $p$ and $\mu$. These comparisons are
of independent interest. Peres, Stauffer, and Steif~\cite[Section~8]{PSS}
asked to show that the diffusion constant on $\Z^d$ is increasing in
each of $p$ and $\mu$ (their Question~1), and even that
$\sigma^2(d,p,\mu)/\mu$ is increasing in $\mu$ (their Question~2).
In their work on nonamenable transitive graphs,
Gu, Jiang, Peres, Shi, Wu, and Yang~\cite[Section~6]{GJPSWYspeed}
conjectured that the speed of escape on any transitive graph is
monotone in each of the same two parameters. On $\Z^d$ we obtain
the following comparisons for the diffusion constant, in every dimension.

\begin{theorem}[Monotonicity of the diffusion constant]\label{thm:comparison}
For every $d\ge1$, $0<p\le1$ and $\mu>0$, the following hold.
\begin{enumerate}
\item For fixed $\mu$, the ratio $\sigma^2(d,p,\mu)/p$ is strictly
increasing in $p\in(0,1]$. Consequently, $\sigma^2(d,p,\mu)$ is
strictly increasing in $p$.
\item For fixed $p$, $\sigma^2(d,p,\mu)$ is concave and nondecreasing
in $\mu$, and $\sigma^2(d,p,\mu)/\mu$ is nonincreasing in $\mu$. If
$0<p<1$, then $\sigma^2(d,p,\mu)$ is strictly increasing in $\mu$.
\item We have
\begin{equation}\label{eq:trivial}
 \frac{p\mu}{d(\mu+2)}\le\sigma^2(d,p,\mu)\le\frac pd,
\end{equation}
and the upper bound is strict for $0<p<1$.
\end{enumerate}
\end{theorem}

Part~(1), together with the last statement of part~(2), answers
Question~1 of~\cite{PSS} affirmatively. (At $p=1$ the walk is simple
random walk and $\sigma^2(d,1,\mu)=1/d$.) Part~(2) shows that the
ratio in their Question~2 is nonincreasing rather than increasing;
indeed $\sigma^2(d,p,\mu)/\mu\le p/(d\mu)$ tends to zero as
$\mu\to\infty$ by~\eqref{eq:trivial}.

We recall the annealed invariance principle of Peres, Stauffer, and
Steif~\cite{PSS}. We include its proof in order to obtain the uniform
integrability in~\eqref{eq:coordinate-variance}, which identifies the
variance of the limit with~\eqref{eq:diffusion-constant}; the existence
of the limit in~\eqref{eq:diffusion-constant} also follows from
\Cref{lem:intro-variational}. For the quenched version, see
Biskup and Rodriguez~\cite[Theorem~1.2]{BR} for $d\ge2$ and
Biskup and Pan~\cite[Theorem~1.3]{BP} for $d=1$.

\begin{theorem}[Annealed Brownian convergence~{\cite[Theorem~3.1]{PSS}}]\label{thm:annealed}
Let $d\ge1$, $0<p\le1$ and $\mu>0$, and let $B$ be standard Brownian
motion in $\R^d$ with coordinates $B_{t,i}:=(B_t)_i$. There is a constant $\sigma:=\sigma(d,p,\mu)>0$
such that under the annealed law $\Pp$, as $s$ tends to infinity,
$(s^{-1/2}X_{st})_{t\ge0}$ converges in distribution to
$(\sigma B_t)_{t\ge0}$ in $D([0,\infty),\R^d)$ with the Skorokhod $J_1$ topology.
For each $1\le i\le d$, $\{X_{t,i}^2/t:t\ge1\}$ is uniformly integrable and
\begin{equation}\label{eq:coordinate-variance}
 \lim_{t\rightarrow\infty}\frac{\E[X_{t,i}^2]}{t}
 =\E[(\sigma B_{1,i})^2]=\sigma^2(d,p,\mu).
\end{equation}
\end{theorem}

\begin{proof}
We recall the regeneration argument of~\cite[Theorem~3.1]{PSS}.
Set $\tau_0:=0$. For $k\ge1$, define
\[
 \tau_k:=\min\left\{n\in\Z:n>\tau_{k-1},\
 \begin{array}{l}
 \text{by time }n\text{ every edge tested by the walk}\\[-2pt]
 \text{has been refreshed since its last test}
 \end{array}\right\}.
\]
For $k\ge0$ put $S_k:=X_{\tau_k}$ and $S_{k,i}:=X_{\tau_k,i}$.
For $k\ge1$ set $Z_k:=\#\{\text{jump attempts in }(\tau_{k-1},\tau_k]\}$.
At time $\tau_k$ the current state of every previously tested edge
comes from a refresh whose outcome the walk has yet to observe.
Thus, conditional on the refresh times and the walk's observations
up to time $\tau_k$, the environment seen from the walk has the
original product law, and the refresh and jump clocks after time
$\tau_k$ are independent of this information. It follows that the triples
\[
 (\tau_k-\tau_{k-1},\,S_k-S_{k-1},\,Z_k),\qquad k\ge1,
\]
are independent and identically distributed. The proof of
\cite[Theorem~1.1]{PSS} gives exponential moments for $\tau_1$ and $Z_1$
(see (6) there), and $\|S_1\|_1\le Z_1$. For $p=1$ we may take $\tau_k:=k$.

Put $m:=\E[\tau_1]$ and $a:=\E[S_{1,1}^2]$. By reflection and coordinate
symmetry, $S_1$ has mean zero and covariance $a\,\mathrm{Id}$.
A single successful step in the first coordinate direction followed by a refresh
before time one has positive probability, so $a>0$.
Donsker's theorem gives convergence of
$(s^{-1/2}S_{\lfloor st\rfloor})_{t\ge0}$ to $\sqrt a\,B$.
For $N(t):=\max\{k:\tau_k\le t\}$, the strong law gives
$N(st)/s$ converging almost surely to $t/m$, uniformly on compact
time intervals. Since the limiting clock is deterministic and Brownian
paths are continuous, the time-changed process
$(s^{-1/2}S_{N(st)})_{t\ge0}$ converges in law to
$(\sqrt a\,B_{t/m})_{t\ge0}$.

For every $T>0$, since $\tau_k\ge k$,
\[
 \sup_{0\le t\le T}\frac{\|X_{st}-S_{N(st)}\|_1}{\sqrt s}
 \le \frac{1}{\sqrt s}\max_{1\le k\le\lfloor sT\rfloor+1}Z_k .
\]
The right side tends to zero in probability by a union bound and the
exponential tail of $Z_1$. Brownian scaling thus gives the claimed
limit with $\sigma^2=a/m$.

Finally, for $t\ge1$ put $\ell:=\lceil t\rceil$. By Doob's maximal
inequality and independence of the centered increments of $S_k$,
\[
 \begin{aligned}
 \E[X_{t,i}^4]
 &\le 8\E\max_{0\le k\le\ell}|S_{k,i}|^4
       +8\E\max_{1\le k\le\ell}Z_k^4\\
 &\le C\E[S_{\ell,i}^4]+8\ell\,\E[Z_1^4]
 \le C_{d,p,\mu}\,t^2 .
 \end{aligned}
\]
Here we used $\E[S_{\ell,i}^4]=\ell\,\E[S_{1,i}^4]+3\ell(\ell-1)a^2$.
Thus the family $\{X_{t,i}^2/t:t\ge1\}$ is bounded in $L^2(\Pp)$ and hence
uniformly integrable. Convergence in law at
time one now gives~\eqref{eq:coordinate-variance}, which identifies
$a/m$ with~\eqref{eq:diffusion-constant} for $i=1$.
\end{proof}

\begin{remark}\label{rem:normalization}
Gu, Jiang, Peres, Shi, Wu, and Yang~\cite[(1.5)]{GJPSWY} define the
diffusion constant using the graph distance $\|X_t\|_1$ in place of
$X_{t,1}$. The two normalizations differ by an explicit factor. Since
$\|x\|_1^2\le d\sum_{i=1}^dx_i^2$, \Cref{thm:annealed} also gives
uniform integrability of $\{\|X_t\|_1^2/t:t\ge1\}$, and therefore
\[
 \lim_{t\rightarrow\infty}\frac{\E[\|X_t\|_1^2]}{t}
 =\sigma^2(d,p,\mu)\,\E\|B_1\|_1^2
 =\left(d+\frac{2d(d-1)}{\pi}\right)\sigma^2(d,p,\mu),
\]
because $\E\bigl[|B_{1,i}|\,|B_{1,j}|\bigr]=2/\pi$ for $i\ne j$.
\end{remark}

\subsection{Strategy of the proof of \texorpdfstring{\Cref{thm:main}}{Theorem 1.1}}
\label{sec:intro-reduction}

We combine the variational formula in \Cref{lem:intro-variational}
with the estimates in \Cref{lem:lower-bound,lem:upper-bound} to obtain
matching bounds in the critical window $|p-\pc|\le\mu^{1/4}$ and then
use the comparison inequalities in \Cref{thm:comparison} to treat
the two remaining regimes.

For a configuration $\eta\in\{0,1\}^{\Ed}$ with law $\Pp_p$, write
$\E_p[f(\eta)]:=\int f(\eta)\,\dd\Pp_p(\eta)$ and use $\pi_p:=\Pp_p$
in $L^2(\pi_p)$. For $e=\{u,v\}\in\Ed$ and $x\in\Z^d$, set
$e\pm x:=\{u\pm x,v\pm x\}$ and $(\theta_x\eta)(e):=\eta(e+x)$.
For $s\in\{0,1\}$, set $\eta^{e,s}(e):=s$ and
$\eta^{e,s}(e'):=\eta(e')$ for $e'\ne e$. We use the single-edge difference
\[
 \partial_e f(\eta):=f(\eta^{e,1})-f(\eta^{e,0}).
\]
It depends only on the edges other than $e$. For $s\in\{0,1\}$,
$f(\eta^{e,s})-f(\eta)=(s-\eta(e))\partial_e f(\eta)$.

For an event $A$, let $\ind_A$ be its indicator, with
$\ind_A(\eta):=1$ on $A$ and $\ind_A(\eta):=0$ on $A^c$.
Write $e_j:=(\ind_{\{i=j\}})_{i=1}^d$ for the $j$th coordinate unit vector.
For $0<p<1$ and $f\in L^2(\pi_p)$, define
\begin{align}
 I_p(f)&:=p(1-p)\sum_{e\in\Ed}\E_p[(\partial_e f(\eta))^2],
       \label{eq:intro-I}\\
 J_p(f)&:=\frac1{2d}\E_p\sum_{\|z\|_1=1}\eta(\{0,z\})
       [z_1+f(\theta_z\eta)-f(\eta)]^2\notag\\*
 &=\frac1d\E_p\sum_{j=1}^d\eta(\{0,e_j\})
       [\ind_{\{j=1\}}+f(\theta_{e_j}\eta)-f(\eta)]^2.
       \label{eq:intro-J}
\end{align}
In~\eqref{eq:intro-I} each undirected edge occurs once. In~\eqref{eq:intro-J}
the terms for $z=e_j$ and $z=-e_j$ have equal expectations by translation invariance.
For $f\in L^2(\pi_1)$ set $I_1(f):=0$ and $J_1(f):=1/d$.
For $0<p\le1$, set
\[
 \operatorname{Dom}(I_p):=\{f\in L^2(\pi_p):I_p(f)<\infty\}.
\]
For the corrected coordinate $x_1+f(\theta_x\eta)$, jumps contribute
$J_p(f)$ to the mean squared increment per unit time. Refreshes
contribute $2\mu I_p(f)$, since a refresh changes the state of an
edge with probability $2p(1-p)$. This suggests minimizing
$J_p(f)+2\mu I_p(f)$ over $f$, which is the content of the following lemma.
\begin{lemma}[Variational formula]\label{lem:intro-variational}
For $d\ge1$, $0<p\le1$ and $\mu>0$,
\begin{equation}\label{eq:intro-variational}
 \sigma^2(d,p,\mu)=\inf_{f\in\operatorname{Dom}(I_p)}\{J_p(f)+2\mu I_p(f)\}.
\end{equation}
If $0<p<1$, the infimum is attained and $\sigma^2(d,p,\mu)<p/d$.
\end{lemma}

Via~\eqref{eq:intro-variational}, a lower bound on $\sigma^2(d,p,\mu)$
requires a lower bound on $J_p(f)+2\mu I_p(f)$ for every admissible
$f$, whereas an upper bound needs only one test function.
\Cref{lem:lower-bound} provides the former and \Cref{lem:upper-bound} the latter.

\begin{lemma}[Lower bounds]\label{lem:lower-bound}
Let $d\ge11$. For every $f\in L^2(\pi_p)$ the following bounds hold.
\begin{enumerate}[label=(\roman*),ref=(\roman*)]
\item\label{item:lower-window}
There exist $c_0>0$ and an integer $n_0\ge1$, depending only on $d$,
such that if $\pc/2\le p\le\pc$, $n\ge n_0$ is an integer and
$(\pc-p)\sqrt n\le c_0$, then
\begin{equation}\label{eq:intro-lower}
 I_p(f)+n^2J_p(f)\gtrsim\sqrt n.
\end{equation}
\item\label{item:lower-super}
If $\pc<p\le1$, then $J_p(f)\gtrsim(p-\pc)^3$.
\end{enumerate}
\end{lemma}

\begin{lemma}[Upper bounds]\label{lem:upper-bound}
Let $d\ge11$.
\begin{enumerate}[label=(\roman*),ref=(\roman*)]
\item\label{item:upper-window}
There exist $a_0\in(0,1]$ and an integer $R_0\ge1$, depending only on
$d$, such that for each integer $R\ge R_0$ and $|p-\pc|\le a_0/(2R^2)$,
there exists $f\in\operatorname{Dom}(I_p)$ satisfying
\begin{equation}\label{eq:intro-upper}
 I_p(f)\lesssim R^2,\qquad J_p(f)\lesssim R^{-6}.
\end{equation}
\item\label{item:upper-sub}
If $\pc/2\le p<\pc$, there exists $g\in\operatorname{Dom}(I_p)$ satisfying
\begin{equation}\label{eq:bary-upper}
 I_p(g)\lesssim(\pc-p)^{-1},\qquad J_p(g)=0.
\end{equation}
\end{enumerate}
\end{lemma}

To see how the scales match, choose $n$ so that $\mu n^2\asymp1$
and balance $\mu R^2$ against $R^{-6}$. Then
$n^{-1/2}\asymp R^{-2}\asymp\mu^{1/4}$.

\begin{proof}[Proof of \Cref{thm:main} given \Cref{thm:comparison} and \Cref{lem:intro-variational,lem:lower-bound,lem:upper-bound}]

Let $c_0$ and $n_0$ be the constants of \Cref{lem:lower-bound}\ref{item:lower-window},
and $a_0$ and $R_0$ those of \Cref{lem:upper-bound}\ref{item:upper-window}.
Decreasing $c_0$ if necessary, we may assume $c_0<1/2$. Set
\[
 p_0:=\frac{\pc}{2},\qquad
 \mu_0^{1/4}:=\min\left\{p_0,\frac{1-\pc}{2},
                 \frac{c_0}{\sqrt{n_0}},\frac{a_0}{2R_0^2}\right\}.
\]
Thus $p_0<\pc-\mu^{1/4}<\pc+\mu^{1/4}<1$ when $0<\mu<\mu_0$.

\emph{Case 1.} $\mu\ge\mu_0$.
By~\eqref{eq:trivial}, $\sigma^2(d,p,\mu)\asymp p$.
The right side of~\eqref{eq:main-bounds} lies between $\mu_0p$ and $p$.
Indeed, $\mu_0\le\mu/(\pc-p)<1$ below the window,
$\mu_0p\le\min\{p,\mu^{3/4}\}$ inside it and
$\mu_0p\le\mu^{3/4}<(p-\pc)^3\le p$ above it.

\emph{Case 2.} $0<\mu<\mu_0$ and $|p-\pc|\le\mu^{1/4}$.
Set $q:=\min\{p,\pc\}$ and $n:=\lfloor c_0^2/\sqrt\mu\rfloor$.
Then $p_0\le q\le\pc$, $n\ge n_0$, $(\pc-q)\sqrt n\le c_0$ and
$2\mu n^2\le1$. By~\eqref{eq:intro-lower},
every $f\in\operatorname{Dom}(I_q)$ satisfies
\[
 J_q(f)+2\mu I_q(f)
 \ge 2\mu\bigl(I_q(f)+n^2J_q(f)\bigr)
 \gtrsim \mu\sqrt n\asymp\mu^{3/4}.
\]
Taking the infimum and applying \Cref{thm:comparison} gives
$\sigma^2(d,p,\mu)\ge(p/q)\sigma^2(d,q,\mu)\gtrsim\mu^{3/4}$.

For the upper bound let $R:=\lfloor\sqrt{a_0/(2\mu^{1/4})}\rfloor$.
Then $R\ge R_0$ and $|p-\pc|\le\mu^{1/4}\le a_0/(2R^2)$.
Using the function in~\eqref{eq:intro-upper} gives
\[
 \sigma^2(d,p,\mu)\le J_p(f)+2\mu I_p(f)
 \lesssim R^{-6}+\mu R^2\asymp\mu^{3/4}.
\]
This proves the middle line of~\eqref{eq:main-bounds} since $p\ge p_0>\mu^{3/4}$.

In particular, Cases~1 and~2 give the following estimate at either endpoint.
\begin{equation}\label{eq:window-edge}
 \sigma^2(d,p,\mu')\asymp(\mu')^{3/4}
 \qquad\text{if }p_0\le p\le1,\quad 0<\mu'<1,\quad |p-\pc|=(\mu')^{1/4}.
\end{equation}
Indeed, when $\mu'\ge\mu_0$, both sides are comparable to one.

\emph{Case 3.} $0<\mu<\mu_0$ and $p_0\le p<\pc-\mu^{1/4}$.
Set $\mu':=(\pc-p)^4>\mu$. By monotonicity of $\sigma^2(d,p,\mu)/\mu$
and~\eqref{eq:window-edge},
\[
 \sigma^2(d,p,\mu)\ge\frac{\mu}{\mu'}\sigma^2(d,p,\mu')
 \gtrsim\frac{\mu}{\pc-p}.
\]
Conversely, testing with $g$ from~\eqref{eq:bary-upper} gives
$\sigma^2(d,p,\mu)\le2\mu I_p(g)\lesssim\mu/(\pc-p)$.
Since $p\ge p_0$, this gives the first line of~\eqref{eq:main-bounds}.

\emph{Case 4.} $0<\mu<\mu_0$ and $0<p<p_0$.
Case~3 at $p_0$ gives $\sigma^2(d,p_0,\mu)\asymp\mu$.
By~\eqref{eq:trivial} and monotonicity of $\sigma^2(d,p,\mu)/p$,
\[
 \frac{p\mu}{3d}\le\sigma^2(d,p,\mu)
 \le\frac p{p_0}\,\sigma^2(d,p_0,\mu)\lesssim p\mu.
\]
This suffices since $\pc-p\asymp1$.

\emph{Case 5.} $0<\mu<\mu_0$ and $p>\pc+\mu^{1/4}$.
Set $\mu':=(p-\pc)^4>\mu$. By monotonicity in $\mu$ and~\eqref{eq:window-edge},
\[
 \sigma^2(d,p,\mu)\le\sigma^2(d,p,\mu')\lesssim(p-\pc)^3.
\]
The reverse bound follows from~\eqref{eq:intro-variational}
and \Cref{lem:lower-bound}\ref{item:lower-super}.
\end{proof}

\begin{remark}[The limit $\mu\downarrow0$]\label{rem:static-limit}
By \Cref{thm:comparison}, the limit
$\sigma^2(d,p,0+):=\lim_{\mu\downarrow0}\sigma^2(d,p,\mu)$ exists.
By \Cref{lem:intro-variational}, and since $J_p$ is continuous on
$L^2(\pi_p)$ and cylinder functions are dense in $L^2(\pi_p)$,
\[
 \sigma^2(d,p,0+)=\inf_{f\in\operatorname{Dom}(I_p)}J_p(f)
 =\inf_{f\in L^2(\pi_p)}J_p(f),
\]
a variational problem for the frozen environment. By \Cref{thm:main},
$\sigma^2(d,p,0+)=0$ for $p\le\pc$ and
$\sigma^2(d,p,0+)\asymp(p-\pc)^3$ for $p>\pc$. The exponent $3$
exceeds the exponent $2$ in~\cite[Theorem~1.1]{GHL} because the
latter concerns the walk started on the infinite cluster, whereas here
the walk starts at the origin, which belongs to an infinite open
cluster with probability $\theta(p)\asymp p-\pc$ by~\cite[Corollary~1.3]{FH}.
Correspondingly, the lower bound in
\Cref{lem:lower-bound}\ref{item:lower-super} comes from the normalized
conductance of large cubes, which by the Einstein relation
in~\cite{GHL} is of order $\theta(p)$ times the diffusion constant of
the walk on the infinite cluster.
\end{remark}

\subsection{Related work}\label{sec:related}

In the early models studied by Boldrighini, Minlos, and Pellegrinotti~\cite{BMP}
and by Bandyopadhyay and Zeitouni~\cite{BZ}, an independent Markov
chain at each site of $\Z^d$ determines the transition probabilities
there. Dolgopyat, Keller, and Liverani~\cite{DKL} proved
a quenched central limit theorem when the transition probabilities
depend weakly on an environment with strong mixing in space and time.
Under a coupling assumption, Redig and V\"ollering~\cite{RV} transferred
mixing estimates for the environment to the process seen from the walker.

Random walk on dynamical percolation is a special case of random walk
among time-dependent conductances. Andres~\cite{Andres} proved a quenched
invariance principle under uniform ellipticity and space-time mixing.
For stationary ergodic conductances in $d\ge2$, Andres, Chiarini,
Deuschel, and Slowik~\cite{ACDS} replaced these assumptions by moment
conditions on the conductances and their reciprocals. In dimension one,
Biskup~\cite{Biskup} showed that finite first moments of both suffice.
In dynamical percolation the conductance of an edge vanishes for as
long as the edge remains closed. The quenched invariance principles of
Biskup and Rodriguez~\cite{BR} for $d\ge2$ and Biskup and Pan~\cite{BP}
for $d=1$ cover this case.

The diffusion constant also describes the response of the walk to a
small bias. Andres, Gantert, Schmid, and Sousi~\cite[Theorem~1.2]{AGSS}
studied the walk on dynamical percolation on $\Z^d$ that proposes a
nearest-neighbor step $z$ with probability proportional to
$\exp(\lambda z_1)$. For $0<p<1$, $\mu>0$ and $\lambda>0$, they proved
that the limiting speed $v(\lambda)$ in the first coordinate is positive
and satisfies the Einstein relation
$\lim_{\lambda\downarrow0}v'(\lambda)=\sigma^2(d,p,\mu)$.

On the discrete torus $(\Z/n\Z)^d$, Peres, Stauffer, and
Steif~\cite[Theorem~1.2]{PSS} proved that for fixed $0<p<\pc$ and
$0<\mu\le1/2$ the joint mixing time of the walk and the environment
is of order $n^2/\mu$. Conditional on the trajectory of the environment,
the walk is a time-inhomogeneous Markov chain. Peres, Sousi, and
Steif~\cite[Theorems~1.3 and~1.4]{PSSexit} adapted the evolving set
method of Morris and Peres~\cite{MP} to this setting. For fixed $p>0$,
$0<\mu\le1/2$ and a given set containing at least half the vertices,
they bounded the quenched mean hitting time of the set by
$C(d,p)n^2\log n/\mu$ with high probability, uniformly over starting
vertices.

For fixed $\pc<p<1$ and $0<\mu\le1/2$, Peres, Sousi, and
Steif~\cite[Theorems~1.3 and~1.6]{PSSsuper} proved that, with high
probability, the walk mixes to within any fixed total variation
error at a randomized stopping time of quenched mean at most
$(n^2+\mu^{-1})(\log n)^a$. The same bound holds for the usual
quenched mixing time when the probability that the origin belongs
to an infinite cluster exceeds $1/2$. On $\Z^d$, their Corollary~1.7
bounds the annealed mean exit time from a ball of large radius $r$,
starting at its center, by $(r^2+\mu^{-1})(\log r)^a$.
Here $a$ may depend on $d$ and $p$.

Their proof uses a time-inhomogeneous version of the coupling of
Diaconis and Fill~\cite{DF}. Conditional on the history of the
size-biased evolving set, the walk is uniform on the current set.
Thus the conditional probability that the walk lies in the giant
cluster equals the fraction of the set in that cluster. When this
fraction is large enough, the isoperimetric estimates of Pete~\cite{Pete}
control the growth of the set. Gu, Jiang, Peres, Shi, Wu, and Yang~\cite[Theorem~1.5]{GJPSWY}
used this method to obtain their supercritical lower bound on the
mean squared displacement.

For finite connected graphs, Hermon and Sousi~\cite{HS} bounded the
maximal expected hitting time of a vertex in terms of the corresponding
quantity for simple random walk on the underlying graph. They also
bounded the joint mixing time using the spectral profile of simple
random walk.
On the complete graph with $n$ vertices, Sousi and
Thomas~\cite[Theorem~1.1]{ST} proved that the joint process exhibits
cutoff at time $3\log n/(2\mu)$ for $p=b/n$ with fixed $b>1$
and $0<\mu\le 1/(n(\log n)^{20})$.

Lelli and Stauffer~\cite[Theorem~1.1 and Corollary~1.4]{LS} studied
random walk on the dynamical Fortuin--Kasteleyn (FK) random-cluster
model, in which each edge is resampled from its conditional law given
the other edges. For any fixed positive cluster weight and sufficiently
small fixed $p>0$, they proved that the joint mixing time on
$(\Z/n\Z)^d$ is of order $n^2/\mu$ for $0<\mu\le1/2$.
Galanis, Goldberg, and Mifsud~\cite[Theorem~1]{GGM} studied this
model on a random $d$-regular graph with $n$ vertices, $d\ge3$.
For cluster weight at least one and $p$ in the subcritical regime
considered there, they proved that the joint mixing time is of order
$\log n$ with high probability whenever $\mu\ge c\log n$ for fixed $c>0$.

\subsection{Organization of the paper}

In \Cref{sec:tools} we prove the variational formula
in \Cref{lem:intro-variational} and introduce the smoothing operator. We use them to establish the monotonicity
properties in \Cref{thm:comparison}.

In \Cref{sec:static} we collect estimates for static percolation.
We use the results of Gu, Hutchcroft, and Li~\cite{GHL} to bound the
normalized conductance of rectangular boxes.

In \Cref{sec:lower} we prove \Cref{lem:lower-bound}. For
part~\ref{item:lower-window}, we join two separated clusters of volume
comparable to $n$ by opening a short path. We close selected edges
along the path so that only vertices of the path can be added to the
union of the two clusters. We use the displacement between the clusters
to bound $I_p(f)+n^2J_p(f)$ from below. For part~\ref{item:lower-super}
we use the conductance lower bound for large cubes.

In \Cref{sec:upper} we prove \Cref{lem:upper-bound}. Below $\pc$ the
test function is the barycenter of the cluster of the origin. In the
critical window we adapt the construction of~\cite{GHL}: we take the
harmonic potential on each open component of a thin rectangular box,
average it over translates of the box, and transfer the result from a
slightly supercritical parameter to $p$ with the smoothing operator.
The conductance bound of \Cref{prop:box-energy}\ref{item:rectangle}
controls $J_p$, and \Cref{lem:smoothing} controls $I_p$.

\begin{notations}
We write $\mathbb N:=\{1,2,\ldots\}$ and use natural logarithms.
The positive constants $c$ and $C$ may vary from line to line.
Unless otherwise stated, they depend only on $d$ and fixed auxiliary
parameters. Subscripts indicate additional dependence.
For $a,b\ge0$, we write $a\lesssim b$, $b\gtrsim a$ or $a=O(b)$
if $a\le Cb$, and $a\asymp b$ if both $a\lesssim b$ and $b\lesssim a$.
Unless otherwise specified, $\Pp$ and $\E$ denote probability and
expectation under the joint law of the environment and the walk.
For $0\le p\le1$, $\Pp_p=\operatorname{Ber}(p)^{\otimes\Ed}$ is the
product measure on $\{0,1\}^{\Ed}$ and $\E_p$ denotes the corresponding
expectation. We write $\pi_p$ for $\Pp_p$ in $L^2(\pi_p)$.
At each fixed time $t$, the configuration $\eta_t:=(\eta_t(e))_{e\in\Ed}$
has law $\Pp_p$, where $\eta_t(e):=\ind_{\{e\text{ is open at time }t\}}$.
We write $\Cov_p(f(\eta),g(\eta)):=\E_p[f(\eta)g(\eta)]-\E_p[f(\eta)]\E_p[g(\eta)]$
and $\Var_p(f(\eta)):=\Cov_p(f(\eta),f(\eta))$.
Subscripts on $\Pp$ and $\E$ may also indicate which variables are sampled.
In iterated averages, the inner draws are conditional on the outer ones.
\end{notations}

\section{The variational formula and the smoothing operator}\label{sec:tools}

\subsection{Proof of the variational formula}\label{sec:variational}

We follow the martingale approach of Kipnis and Varadhan~\cite{KV}
and of De Masi, Ferrari, Goldstein, and Wick~\cite{DMFGW}.
We add a correction to $X_{t,1}$ to cancel its drift. The second moment of
the resulting martingale gives the diffusion constant, and completing
the square proves that the correction is optimal.

\begin{proof}[Proof of \Cref{lem:intro-variational}]
For $p=1$ both sides of~\eqref{eq:intro-variational} equal $1/d$.
Let $0<p<1$. The environment seen from the walk,
$\zeta_t:=\theta_{X_t}\eta_t$, has generator
\begin{equation}\label{eq:environment-generator}
 (\mathcal L_\mu g)(\eta)
 :=\mu\sum_{e\in\Ed}(p-\eta(e))\partial_e g(\eta)
 +\frac1{2d}\sum_{\|z\|_1=1}\eta(\{0,z\})
     [g(\theta_z\eta)-g(\eta)]
\end{equation}
on cylinder functions $g(\eta)$, which depend on finitely many edges.

In $L^2(\pi_p)$, write $\langle f,g\rangle_{L^2(\pi_p)}:=\E_p[f(\eta)g(\eta)]$ and
$\|g\|_{L^2(\pi_p)}:=\langle g,g\rangle_{L^2(\pi_p)}^{1/2}$. The refresh part of $\mathcal L_\mu$ is diagonal on
the orthogonal basis $\prod_{e\in A}(\eta(e)-p)$ indexed by finite
edge sets $A$, with eigenvalues $-\mu|A|$. The jump part is bounded
and symmetric by translation invariance and the pairing of $z$ with
$-z$. Thus $\mathcal L_\mu$ is essentially self-adjoint on cylinder
functions, and $(\zeta_t)_{t\ge0}$ is stationary and reversible
with marginal law $\Pp_p$. Write $L_\mu$ for the closure of
$-\mathcal L_\mu$, a nonnegative self-adjoint operator on $L^2(\pi_p)$.
The transition semigroup of $(\zeta_t)_{t\ge0}$ is a strongly
continuous contraction semigroup on $L^2(\pi_p)$ whose generator
extends $\mathcal L_\mu$ on cylinder functions. Since $-L_\mu$ is
maximal dissipative, this generator equals $-L_\mu$, so the transition
semigroup is $e^{-L_\mu t}$.
We condition on all edges except $e$ in the refresh term. Pairing each jump
with its reverse gives the factor $\tfrac12\cdot\tfrac1{2d}$ in the quadratic form
\[
 \|L_\mu^{1/2}g\|_{L^2(\pi_p)}^2
 =\mu I_p(g)+\frac1{4d}\E_p\sum_{\|z\|_1=1}
   \eta(\{0,z\})[g(\theta_z\eta)-g(\eta)]^2.
\]
In~\eqref{eq:intro-I}, the summand for $e$ counts the squared norms
of precisely the components with $e\in A$. Thus $I_p$ weights each
component by $|A|$, which gives both the form domain
$\operatorname{Dom}(I_p)$ and the product Poincar\'e
inequality (see Boucheron, Lugosi, and Massart~\cite[Theorem~3.1]{BLM})
\begin{equation}\label{eq:poincare}
 \Var_p(g(\eta))\le p(1-p)\sum_{e\in\Ed}
 \E_p[(\partial_e g(\eta))^2]=I_p(g).
\end{equation}

Set $j(\eta):=[\eta(\{0,e_1\})-\eta(\{0,-e_1\})]/(2d)$.
Then $\E_p[j(\eta)]=0$ and the drift of $X_{t,1}$ is $j(\zeta_t)$.
For any $g\in\operatorname{Dom}(I_p)$, translation invariance gives
\[
 \frac1{2d}\E_p\sum_{\|z\|_1=1}
 \eta(\{0,z\})z_1 g(\theta_z\eta)=-\langle j,g\rangle_{L^2(\pi_p)}.
\]
Expanding~\eqref{eq:intro-J} therefore gives
\begin{equation}\label{eq:J-expansion}
 J_p(g)+2\mu I_p(g)
 =\frac pd-4\langle j,g\rangle_{L^2(\pi_p)}+2\|L_\mu^{1/2}g\|_{L^2(\pi_p)}^2.
\end{equation}
In particular, $J_p+2\mu I_p$ is continuous in the form norm.
By~\eqref{eq:poincare}, $L_\mu\ge\mu$ on mean-zero functions, so
$\|e^{-L_\mu t}j\|_{L^2(\pi_p)}\le e^{-\mu t}\|j\|_{L^2(\pi_p)}$.
Integrating the semigroup in $L^2(\pi_p)$ therefore gives a solution
of the Poisson equation,
\[
 f(\eta):=\int_0^\infty (e^{-L_\mu t}j)(\eta)\,\dd t,\qquad
 (\mathcal L_\mu f)(\eta)=-j(\eta)\qquad \Pp_p\text{-a.s.}
\]

For a cylinder function $g(\eta)$, subtracting the drift gives the
square-integrable martingale
\[
 M_t(g):=X_{t,1}+g(\zeta_t)-g(\zeta_0)
       -\int_0^t\bigl[j(\zeta_s)+(\mathcal L_\mu g)(\zeta_s)\bigr]\,\dd s.
\]
When the walk is at $x$ and sees the environment $\eta$, a jump by $z$
contributes $z_1+g(\theta_z\eta)-g(\eta)$. Refreshing the lattice edge $e+x$
to $s$ contributes $(s-\eta(e))\partial_e g(\eta)$. Under stationarity,
$s$ and $\eta(e)$ are independent Bernoulli variables of parameter
$p$, both independent of $\partial_e g(\eta)$. The martingale
isometry thus gives
\[
 \E[M_t(g)^2]
 =tJ_p(g)+2t\mu p(1-p)\sum_{e\in\Ed}\E_p[(\partial_e g(\eta))^2]
 =t\bigl[J_p(g)+2\mu I_p(g)\bigr].
\]
Approximate $f$ by cylinder functions in the graph norm of
$\mathcal L_\mu$. This gives convergence in the form norm, hence
convergence of $J_p+2\mu I_p$ by~\eqref{eq:J-expansion}, and, by
stationarity, convergence of $M_t(g)$ in $L^2(\Pp)$ at each fixed $t$.
Thus the identity holds for the martingale
\[
 M_t(f)=X_{t,1}+f(\zeta_t)-f(\zeta_0).
\]
The reverse triangle inequality and stationarity give
\[
 \left|\sqrt{\frac{\E[X_{t,1}^2]}{t}}-\sqrt{J_p(f)+2\mu I_p(f)}\right|
 \le\frac{\|f(\zeta_t)-f(\zeta_0)\|_{L^2(\Pp)}}{\sqrt t}
 \le\frac{2\|f\|_{L^2(\pi_p)}}{\sqrt t}.
\]
Hence $\sigma^2(d,p,\mu)=J_p(f)+2\mu I_p(f)$ by~\eqref{eq:diffusion-constant}.

Since $L_\mu f=j$, we have
$\langle j,g\rangle_{L^2(\pi_p)}=\langle L_\mu^{1/2}f,L_\mu^{1/2}g\rangle_{L^2(\pi_p)}$
for $g\in\operatorname{Dom}(I_p)$. Completing the square
in~\eqref{eq:J-expansion} and taking $g=f$ yield
\[
 J_p(g)+2\mu I_p(g)=\sigma^2(d,p,\mu)+2\|L_\mu^{1/2}(g-f)\|_{L^2(\pi_p)}^2,
 \qquad
 \sigma^2(d,p,\mu)=\frac pd-2\|L_\mu^{1/2}f\|_{L^2(\pi_p)}^2.
\]
Thus $f$ attains the infimum in~\eqref{eq:intro-variational}, and
$\sigma^2(d,p,\mu)<p/d$ because $L_\mu f=j\ne0$.
\end{proof}

\subsection{The smoothing operator}\label{sec:smoothing}

The variational formula compares different refresh rates directly,
since only the coefficient of $I_p$ changes. To compare $p<q$, we
need to turn a test function for $\Pp_q$ into one for $\Pp_p$.
On the infinite lattice, the fraction of open edges in growing cubes
centered at the origin converges almost surely to $p$ under $\Pp_p$
and to $q$ under $\Pp_q$. Thus the two laws are mutually singular,
and a function in $L^2(\pi_q)$ need not be defined on a set of full
$\Pp_p$-measure. We couple the two laws by opening extra edges and
average over the additional randomness.

\begin{definition}[Smoothing operator]\label{def:smoothing}
Let $0<p<q<1$ and $r:=(q-p)/(1-p)$. Write $Y\sim\lambda$ when $Y$
has law $\lambda$. Sample $\eta_p\sim\Pp_p$ and $\xi\sim\Pp_r$
independently and set $\eta_q:=\eta_p\vee\xi$, where
$a\vee b:=\max\{a,b\}$ is applied edge by edge. Then $\eta_q\sim\Pp_q$. For $f\in L^2(\pi_q)$ define
\begin{equation}\label{eq:smoothing-def}
 (T_{p,q}f)(\eta_p):=\E[f(\eta_q)\mid\eta_p].
\end{equation}
Here $\E$ and $\Var$ refer to this coupling. We write
$T:=T_{p,q}$ when $p$ and $q$ are clear.
\end{definition}

The operator $T$ is linear, preserves the mean and commutes with
translations. Conditional Jensen gives
$\|Tf\|_{L^2(\pi_p)}\le\|f\|_{L^2(\pi_q)}$. The next lemma explains
the smoothing effect of this averaging. Besides comparing the two
terms of the variational formula separately, we can control $I_p(Tf)$
by the variance lost in the averaging, even when $I_q(f)$ is infinite.

\begin{lemma}[Estimates for the smoothing operator]\label{lem:smoothing}
For $0<p<q<1$ and $f\in L^2(\pi_q)$,
\begin{align}
 J_p(Tf)&\le\frac pq J_q(f),\label{eq:transportJ}\\
 I_p(Tf)&\le\frac{p(1-q)}{q(1-p)}I_q(f),\label{eq:transportI}\\
 I_p(Tf)&\le\frac{p(1-q)}{q-p}
 \bigl(\Var_q(f(\eta_q))-\Var_p((Tf)(\eta_p))\bigr).\label{eq:smoothing}
\end{align}
In particular, $Tf\in\operatorname{Dom}(I_p)$. For every
$g\in\operatorname{Dom}(I_q)$,
\begin{equation}\label{eq:split-I}
 I_p(Tf)\le 2I_q(g)+\frac{2}{q-p}\|f-g\|_{L^2(\pi_q)}^2.
\end{equation}
\end{lemma}

\begin{proof}
Fix $\|z\|_1=1$. Since $T$ commutes with translations,
\[
 z_1+(Tf)(\theta_z\eta_p)-(Tf)(\eta_p)
 =\E[z_1+f(\theta_z\eta_q)-f(\eta_q)\mid\eta_p].
\]
Given $\eta_q$, each open edge is retained in $\eta_p$ with
probability $p/q$ by independence across edges. Conditional Jensen
followed by conditioning on $\eta_q$ now gives~\eqref{eq:transportJ},
\[
 \begin{aligned}
 J_p(Tf)
 &\le \frac1{2d}\E\sum_{\|z\|_1=1}
 \eta_p(\{0,z\})[z_1+f(\theta_z\eta_q)-f(\eta_q)]^2\\
 &=\frac pq\, J_q(f).
 \end{aligned}
\]

Now fix any edge $e$. Use the same $\xi$ when setting $\eta_p(e)$
to one and to zero. The two resulting configurations
differ precisely when $\xi(e)=0$. Since $\partial_e f(\eta_q)$ does not
depend on the state of $e$, this gives
\begin{equation}\label{eq:coupled-gradient}
 \partial_e(Tf)(\eta_p)=(1-r)\E[\partial_e f(\eta_q)\mid\eta_p].
\end{equation}
Jensen's inequality and $1-r=(1-q)/(1-p)$ give~\eqref{eq:transportI},
\[
 I_p(Tf)\le p(1-p)(1-r)^2\sum_{e\in\Ed}\E_q[(\partial_e f(\eta_q))^2]
 =\frac{p(1-q)}{q(1-p)}I_q(f).
\]

For~\eqref{eq:smoothing}, condition on $\eta_p$ and put
\[
 Z(\eta_p,\eta_q):=f(\eta_q)-(Tf)(\eta_p),\qquad
 a_e(\eta_p):=\ind_{\{\eta_p(e)=0\}}\partial_e(Tf)(\eta_p).
\]
Only a closed edge of $\eta_p$ can transmit a change in $\xi(e)$
to $\eta_q$. Conditioning further on $\xi(e)$ and using
\eqref{eq:coupled-gradient}, we get
\[
 \E[Z(\eta_p,\eta_q)(\xi(e)-r)\mid\eta_p]
 =r(1-r)\ind_{\{\eta_p(e)=0\}}
     \E[\partial_e f(\eta_q)\mid\eta_p]=r a_e(\eta_p).
\]
Given $\eta_p$, the variables $\xi(e)-r$ are orthogonal in $L^2(\pi_r)$
and have variance $r(1-r)$. Bessel's inequality, first for finitely many edges
and then by monotone convergence, yields
\[
 \frac r{1-r}\sum_{e\in\Ed} a_e(\eta_p)^2
 =\sum_{e\in\Ed}\frac{\E[Z(\eta_p,\eta_q)(\xi(e)-r)\mid\eta_p]^2}{r(1-r)}
 \le\E[Z(\eta_p,\eta_q)^2\mid\eta_p]=\Var(f(\eta_q)\mid\eta_p).
\]
Here $\Var(f(\eta_q)\mid\eta_p)=\Var_r(f(\eta_p\vee\xi))$, with
$\eta_p$ fixed and $\xi\sim\Pp_r$.
Since $\partial_e(Tf)(\eta_p)$ does not depend on $\eta_p(e)$,
$I_p(Tf)=p\sum_{e\in\Ed}\E_p[a_e(\eta_p)^2]$. Averaging over
$\eta_p$ and using the law of total variance gives
\[
 I_p(Tf)\le\frac{p(1-r)}r\,\E_p[\Var(f(\eta_q)\mid\eta_p)]
 =\frac{p(1-q)}{q-p}\bigl(\Var_q(f(\eta_q))-\Var_p((Tf)(\eta_p))\bigr).
\]
In particular $I_p(Tf)$ is finite.

Finally, apply~\eqref{eq:transportI} to $g(\eta_q)$ and~\eqref{eq:smoothing}
to the error $f(\eta_q)-g(\eta_q)$. By linearity,
\[
 \begin{aligned}
 I_p(Tf)&\le 2I_p(Tg)+2I_p(T(f-g))\\
 &\le 2I_q(g)+\frac{2p(1-q)}{q-p}\Var_q(f(\eta_q)-g(\eta_q))\\
 &\le 2I_q(g)+\frac{2}{q-p}\|f-g\|_{L^2(\pi_q)}^2,
 \end{aligned}
\]
as claimed.
\end{proof}

\begin{proof}[Proof of \Cref{thm:comparison}]
Let $0<p<1$. By \Cref{lem:intro-variational}, the infimum
in~\eqref{eq:intro-variational} is attained at some
$f_{p,\mu}\in\operatorname{Dom}(I_p)$, and $I_p(f_{p,\mu})>0$.
Indeed, otherwise $f_{p,\mu}$ is constant by~\eqref{eq:poincare}, and
then $\sigma^2(d,p,\mu)=J_p(0)=p/d$, contrary to
\Cref{lem:intro-variational}.

For $0<p<q<1$ and $f\in\operatorname{Dom}(I_q)$, take $T=T_{p,q}$.
By~\eqref{eq:transportJ}, \eqref{eq:transportI} and
$1-\frac{1-q}{1-p}=\frac{q-p}{1-p}$,
\[
 \frac{\sigma^2(d,p,\mu)}p
 \le\frac{J_p(Tf)+2\mu I_p(Tf)}p
 \le\frac{J_q(f)+2\mu I_q(f)}q-\frac{2\mu(q-p)}{q(1-p)}\,I_q(f).
\]
Taking $f=f_{q,\mu}$ gives
\[
 \frac{\sigma^2(d,p,\mu)}p<\frac{\sigma^2(d,q,\mu)}q.
\]
This also holds for $q=1$, since $\sigma^2(d,p,\mu)<p/d$ by
\Cref{lem:intro-variational} and $\sigma^2(d,1,\mu)=1/d$. Since
$\sigma^2(d,p,\mu)>0$ by the lower bound in~\eqref{eq:trivial} proved
below, $\sigma^2(d,p,\mu)$ is strictly increasing in $p$.

For $0<\mu\le\mu'$, taking infima over $f\in\operatorname{Dom}(I_p)$ in
\[
 \frac{\mu}{\mu'}\bigl[J_p(f)+2\mu'I_p(f)\bigr]
 \le J_p(f)+2\mu I_p(f)\le J_p(f)+2\mu'I_p(f)
\]
gives both monotonicity statements in the refresh rate. As an
infimum of affine functions of $\mu$, $\sigma^2(d,p,\mu)$ is concave
in $\mu$. If $0<p<1$ and $\mu<\mu'$, then
\[
 \sigma^2(d,p,\mu)\le J_p(f_{p,\mu'})+2\mu I_p(f_{p,\mu'})
 =\sigma^2(d,p,\mu')-2(\mu'-\mu)I_p(f_{p,\mu'})<\sigma^2(d,p,\mu').
\]

For the lower bound in~\eqref{eq:trivial}, let
$f\in\operatorname{Dom}(I_p)$. By translation invariance
and~\eqref{eq:poincare}, for each $\|z\|_1=1$,
\[
 \E_p\!\left[\eta(\{0,z\})[f(\theta_z\eta)-f(\eta)]^2\right]
 \le\|f\circ\theta_z-f\|_{L^2(\pi_p)}^2\le4\Var_p(f(\eta))\le4 I_p(f).
\]
Applying the triangle inequality in~\eqref{eq:intro-J}
and then Cauchy--Schwarz yields
\[
 \sqrt{p/d}=\sqrt{J_p(0)}
 \le\sqrt{J_p(f)}+2\sqrt{I_p(f)}
 \le\sqrt{1+2/\mu}\,\sqrt{J_p(f)+2\mu I_p(f)}.
\]
Squaring and taking the infimum proves the lower bound
in~\eqref{eq:trivial}. Testing with $f=0$ gives the upper bound, which
is strict for $0<p<1$ by \Cref{lem:intro-variational}.
\end{proof}

\section{Static estimates}\label{sec:static}

We collect the static percolation estimates for \Cref{lem:lower-bound,lem:upper-bound}. Throughout the whole section, we assume that $d\ge11$.

\subsection{Cluster sizes and diameters}\label{sec:clusters}

A {\bf cluster} $\cC$ is a nonempty connected subgraph of $\Z^d$.
We identify a cluster with its vertex set in set operations and write
$|\cC|$ for its number of vertices and $E(\cC)$ for its edge set.
Let $\cC_\eta(x)$ be the open cluster of $x$ in $\eta$. We set
$\{x\leftrightarrow y\}:=\{y\in\cC_\eta(x)\}$.
We define the critical {\bf two-point function} on $\Z^d$ by
\[
 \tau(x):=\Pp_{\pc}(0\leftrightarrow x).
\]

For $x\in\Z^d$, let $|x|:=(\sum_{i=1}^d x_i^2)^{1/2}$ be the Euclidean norm and
$\|x\|_\infty:=\max_{1\le i\le d}|x_i|$.
For vertices $x,y$ in a graph $G$, define the graph distance by
\[
 \dist_G(x,y):=\inf\{m\ge0:\text{there is a path of length }m
 \text{ from }x\text{ to }y\text{ in }G\},
\]
with $\inf\varnothing:=+\infty$. On a cluster $\cC$, we use the
intrinsic distance $\dist_\cC$ and the Euclidean distance to define
\[
 \begin{aligned}
 \diam_{\rm int}\cC&:=\sup_{u,v\in\cC}\dist_\cC(u,v),
 &\diam_{\rm ext}\cC&:=\sup_{u,v\in\cC}|u-v|,\\
 \rad_{\rm int}\cC_\eta(x)&:=\sup_{v\in\cC_\eta(x)}\dist_{\cC_\eta(x)}(x,v),
 &\rad_{\rm ext}\cC_\eta(x)&:=\sup_{v\in\cC_\eta(x)}|x-v|.
 \end{aligned}
\]
For a nonempty finite set $S$, we write $u\sim S$ for a uniform
draw from $S$, with $\Pp_{u\sim S}(u\in A):=|A\cap S|/|S|$.
For a finite cluster $\cC$, we draw from its vertex set. Thus the
first coordinate of its barycenter is
\begin{equation}\label{eq:barycentre}
 \bar x_1(\cC):=\E_{u\sim\cC}[u_1]=\frac{1}{|\cC|}\sum_{u\in\cC}u_1.
\end{equation}

\begin{lemma}[One-arm and cluster estimates]\label{lem:static}
Let $0\le p\le\pc$. The following estimates hold.
\begin{enumerate}[label=(\roman*),ref=(\roman*)]
\item The critical two-point function satisfies
\begin{equation}\label{eq:two-point}
 \tau(x)\asymp(1+|x|)^{2-d}
 \qquad(x\in\Z^d).
\end{equation}
\item The size of the origin cluster satisfies
\begin{equation}\label{eq:cluster-tail}
 \Pp_p(|\cC_\eta(0)|\ge n)\lesssim n^{-1/2}
 \qquad(n\in\mathbb N).
\end{equation}
There exists $c_0>0$ depending only on $d$ such that for $(\pc-p)\sqrt n\le c_0$, we have $\Pp_p(|\cC_\eta(0)| \ge n) \asymp n^{-1/2}$.
\item The extrinsic radius of the origin cluster satisfies
\begin{equation}\label{eq:extrinsic}
 \Pp_p\bigl(\rad_{\rm ext}\cC_\eta(0)\ge r\bigr)\lesssim r^{-2}
 \qquad(r\in\mathbb N).
\end{equation}
\item The intrinsic radius of the origin cluster satisfies
\begin{equation}\label{eq:intrinsic}
 \Pp_p\bigl(\rad_{\rm int}\cC_\eta(0)\ge r\bigr)\lesssim r^{-1}
 \qquad(r\in\mathbb N).
\end{equation}
\end{enumerate}
\end{lemma}

\begin{proof}
Fitzner and van der Hofstad~\cite[Theorem~1.4]{FH}, using the method
of Hara~\cite{Hara}, proved that
$|x|^{d-2}\tau(x)$ has a finite positive limit as $|x|$ tends to
infinity. This gives \eqref{eq:two-point}, as used by Gu, Hutchcroft,
and Li~\cite{GHL} and by Chatterjee, Hanson, and Sosoe~\cite{CHS}.
The critical one-arm estimate of Kozma and Nachmias~\cite{KN11}
(see~\cite[Theorem~1.6]{FH}) and monotonicity give \eqref{eq:extrinsic},
since $\|x\|_\infty\ge |x|/\sqrt d$. The triangle condition
$\sum_{x,y}\tau(x)\tau(y-x)\tau(y)<\infty$ holds by
\cite[Corollary~1.3]{FH}. Under the triangle condition, the upper
bound in \eqref{eq:cluster-tail} goes back to Barsky and
Aizenman~\cite{BA}, and \eqref{eq:intrinsic} to Kozma and
Nachmias~\cite{KN09}. In the form used here, both follow from
Hutchcroft~\cite[Lemma~2.1]{Hutch},
since the number of edges touching a cluster dominates its volume.
For the lower bound choose $c_0>0$ small enough to apply
\cite[Proposition~4.3]{Hutch}.
This gives
\[
 \Pp_p(|\cC_\eta(0)|\ge n)\gtrsim n^{-1/2}\exp[-Cn(\pc-p)^2]
 \gtrsim n^{-1/2}
\]
whenever $(\pc-p)\sqrt n\le c_0$.
\end{proof}

\begin{lemma}[Cluster estimates near criticality]\label{lem:tails}
Allow the size and diameter of the origin cluster to be infinite,
and write $a\wedge b:=\min\{a,b\}$.
\begin{enumerate}[label=(\roman*),ref=(\roman*)]
\item For sufficiently large $R$ and $\pc<q\le\pc+R^{-2}$, the size
and extrinsic diameter of the origin cluster satisfy
\begin{equation}\label{eq:windowtails}
 \begin{aligned}
 \Pp_q(|\cC_\eta(0)|\ge s)&\lesssim s^{-1/2} &&(1\le s\le 2R^4),\\
 \Pp_q(\diam_{\rm ext}\cC_\eta(0)\ge r)&\lesssim r^{-2} &&(1\le r\le R).
 \end{aligned}
\end{equation}
\item For the same $R$ and $q$, the truncated moments satisfy
\begin{equation}\label{eq:truncated}
 \E_q[|\cC_\eta(0)|\wedge 2R^4]
 +\E_q\bigl[(\diam_{\rm ext}\cC_\eta(0)\wedge R)^4\bigr]\lesssim R^2.
\end{equation}
\item For $\pc/2\le p<\pc$, the corresponding moments without
truncation satisfy
\begin{equation}\label{eq:submoments}
 \E_p|\cC_\eta(0)|+\E_p\bigl[(\diam_{\rm ext}\cC_\eta(0))^4\bigr]
 \lesssim(\pc-p)^{-1}.
\end{equation}
\end{enumerate}
\end{lemma}
\begin{proof}
By \cite[Lemma~2.1]{Hutch}, under the triangle condition the number
of edges touching the origin cluster has upper tail bounded by
$C(s^{-1/2}+q-\pc)$ at level $s$. This number dominates $|\cC_\eta(0)|$ on
$\Z^d$. Since $q-\pc\le R^{-2}\le\sqrt{2}\,s^{-1/2}$ for $s\le2R^4$,
this proves the volume bound in \eqref{eq:windowtails}, including
the contribution of infinite clusters.

For large $r$, put $m:=\lfloor r/(2\sqrt d)\rfloor$.
If $\diam_{\rm ext}\cC_\eta(0)\ge r$, then the origin is connected to a
vertex $x$ with $\|x\|_\infty=m$. Since $q-\pc\le R^{-2}\le m^{-2}$,
the one-arm estimate~\cite[Lemma~2.9]{GJPSWY} gives
$\Pp_q(\diam_{\rm ext}\cC_\eta(0)\ge r)\lesssim m^{-2}\lesssim r^{-2}$.
Increasing the constant covers bounded $r$.

Integrating \eqref{eq:windowtails} gives \eqref{eq:truncated}, since
\[
 \begin{aligned}
 \E_q[|\cC_\eta(0)|\wedge 2R^4]
 &=\int_0^{2R^4}\Pp_q(|\cC_\eta(0)|>t)\dd t\\
 &\lesssim 1+\int_1^{2R^4}t^{-1/2}\dd t\lesssim R^2,\\
 \E_q\bigl[(\diam_{\rm ext}\cC_\eta(0)\wedge R)^4\bigr]
 &=\int_0^R 4t^3\Pp_q(\diam_{\rm ext}\cC_\eta(0)>t)\dd t\\
 &\lesssim 1+\int_1^R t^3t^{-2}\dd t\lesssim R^2.
 \end{aligned}
\]

For $\pc/2\le p<\pc$, the mean-field susceptibility bound of Aizenman
and Newman~\cite{AN} (see also~\cite[(2.2)]{GHL}) gives
$\E_p|\cC_\eta(0)|\lesssim(\pc-p)^{-1}$. Since the diameter is at most
twice the radius, the subcritical one-arm estimate~\cite[Theorem~1]{CHS} gives
\[
 \E_p\bigl[(\diam_{\rm ext}\cC_\eta(0))^4\bigr]
 \lesssim1+\int_1^\infty r e^{-cr\sqrt{\pc-p}}\dd r
 \lesssim(\pc-p)^{-1}.
\]
\end{proof}

\subsection{Cluster averaging and exploration}

Throughout this subsection $0<p\le\pc$ and $n\ge1$ is an integer.
By \eqref{eq:cluster-tail}, all open clusters are almost surely finite.

Mass transport allows us to reroot the origin cluster at a uniform
vertex. In $\E_p\E_{x\sim\cC_\eta(0)}$
we first sample the configuration and then, conditional on it,
choose $x$ uniformly from $\cC_\eta(0)$.

\begin{lemma}[Cluster averaging by mass transport]\label{lem:cluster-average}
For any nonnegative measurable $g(\eta,x)$ satisfying
$g(\theta_z\eta,x)=g(\eta,x+z)$, we have
\begin{equation}\label{eq:cluster-average}
 \E_p g(\eta,0)
 =\E_p\!\left[\E_{x\sim\cC_\eta(0)}[g(\eta,x)]\right].
\end{equation}
The identity also holds if $\E_p|g(\eta,0)|<\infty$.
\end{lemma}
\begin{proof}
Let each vertex $u$ distribute mass $g(\eta,u)$ uniformly over $\cC_\eta(u)$.
The mass sent to $v$ is
$F(\eta,u,v):=g(\eta,u)\ind_{\{v\in\cC_\eta(u)\}}/|\cC_\eta(u)|$.
Translation invariance and Tonelli's theorem give
\[
 \E_p\sum_v F(\eta,0,v)
 =\sum_v\E_p F(\eta,-v,0)
 =\E_p\sum_u F(\eta,u,0).
\]
The two sides are exactly those of \eqref{eq:cluster-average}.
For signed $g(\eta,x)$, apply the identity to its positive and negative parts.
\end{proof}

For convolution on $\Z^d$ we write
$(f*g)(x):=\sum_{y\in\Z^d}f(y)g(x-y)$ whenever the sum converges
absolutely. Set $\tau^{*1}:=\tau$ and $\tau^{*(j+1)}:=\tau^{*j}*\tau$.
Let $H:=\tau*\tau$ and
$k(x):=(1+|x|)^{6-d}$. Applying the convolution bound of Hara, van der
Hofstad, and Slade~\cite[Proposition~1.7(i)]{HHS} to \eqref{eq:two-point}
gives
\begin{equation}\label{eq:diagrams}
 H(x)\lesssim(1+|x|)^{4-d},\qquad
 \tau^{*j}(x)\lesssim(1+|x|)^{2j-d}\ (j=3,4),
 \qquad \sum_x H(x)k(x)<\infty.
\end{equation}

The last assertion holds since the summand is
$\lesssim (1+|x|)^{10-2d}$, which is summable when $d \ge 11$.
This is the only place where our own arguments need $d>10$: the other
bounds in~\eqref{eq:diagrams} hold for $d>8$, and elsewhere the
dimension enters only through the results cited in
\Cref{lem:static,lem:tails} and \Cref{prop:box-energy}.

Revealing the origin cluster leaves independent percolation on its
complement. We need the following two bounds uniformly over subgraphs
to control the conditional variance in \Cref{lem:pair}.

For a deterministic subgraph $G$ of $\Z^d$ with edge set $E(G)$,
let $\Pp_p^G:=\operatorname{Ber}(p)^{\otimes E(G)}$, with expectation
$\E_p^G$, variance $\Var_p^G$ and covariance $\Cov_p^G$. For $\eta\sim\Pp_p^G$ write
$\cC_\eta^G(x)$ for the open cluster of $x$ in $G$.
Under $\Pp_p^G$, the event $x\leftrightarrow y$ refers to open paths in $G$.

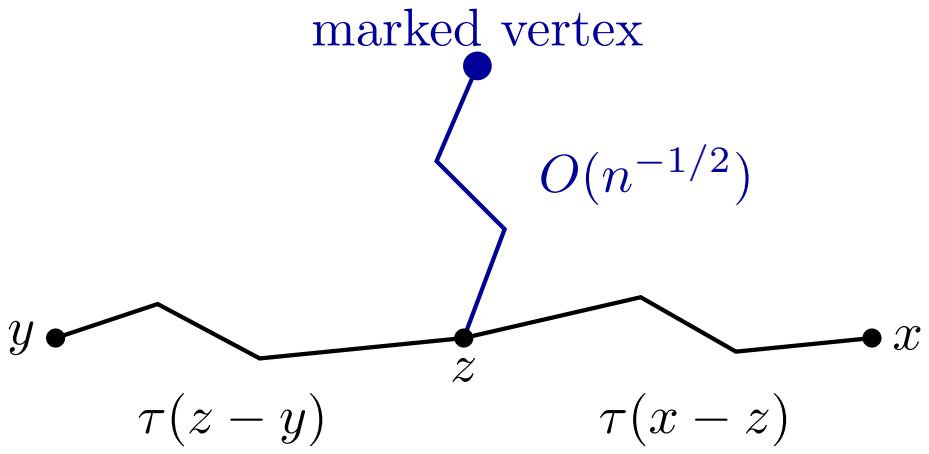
\begin{figure}[htbp]
\centering
\begin{tikzpicture}[scale=.9,every node/.style={font=\small}]
 \coordinate (z) at (0,0);
 \draw[thick] (-3,0)--(-2.25,.25)--(-1.5,-.15)--(z);
 \draw[thick] (z)--(1.3,.3)--(2,-.1)--(3,0);
 \draw[thick,blue!60!black] (z)--(.3,.8)--(-.2,1.3)--(.1,2);
 \fill (z) circle(2pt) node[below] {$z$};
 \fill (-3,0) circle(2pt) node[left] {$y$};
 \fill (3,0) circle(2pt) node[right] {$x$};
 \fill[blue!60!black] (.1,2) circle(3pt) node[above] {marked vertex};
 \node at (-1.7,-.6) {$\tau(z-y)$};
 \node at (1.7,-.6) {$\tau(x-z)$};
 \node[blue!60!black,right] at (.4,1.2) {$O(n^{-1/2})$};
\end{tikzpicture}
\caption{A connecting tree for $x,y$ and a marked vertex has three
edge-disjoint branches from a common vertex $z$. The marked branch
contributes $O(n^{-1/2})$. Summing the other two branches over $z$
produces the convolution $H=\tau*\tau$.}
\label{fig:marked-tree}
\end{figure}

\begin{lemma}[Large-cluster profile]\label{lem:profile}
Uniformly over subgraphs $G$ of $\Z^d$ and $x,y\in G$,
\begin{equation}\label{eq:profile}
 \Pp_p^G(x\in \cC_\eta^G(y),\,|\cC_\eta^G(y)|\ge n)
 \lesssim n^{-1/2}H(x-y).
\end{equation}
\end{lemma}
\begin{proof}
Independently mark each vertex with probability $1-e^{-1/n}$.
Here $\Pp$ denotes the joint law of $\eta\sim\Pp_p^G$ and the marks.
For each $u\in G$, domination by full-lattice percolation and \eqref{eq:cluster-tail} give
\[
 \Pp(u\leftrightarrow\text{a mark})
 \le\E_p\min\{|\cC_\eta(0)|/n,1\}
 =\frac1n\sum_{j=1}^n\Pp_p(|\cC_\eta(0)|\ge j)\lesssim n^{-1/2}.
\]
Given that $\cC_\eta^G(y)$ is a finite cluster $\cC$ of size $s\ge n$,
the probability that $\cC$ contains
a mark is $1-e^{-s/n}\ge1-e^{-1}$. If $x,y$ and a marked vertex are connected, a
connecting tree has a branch point $z$ and three edge-disjoint
branches, allowing a branch of length zero. The mark is required only on the third branch (Figure~\ref{fig:marked-tree}). Applying the inequality of van den Berg and Kesten~\cite{BK} to
edge and mark coordinates, first in finite boxes and then by exhaustion, gives
\begin{align*}
 &(1-e^{-1})\Pp_p^G(x\in \cC_\eta^G(y),\ |\cC_\eta^G(y)|\ge n)\\
 &\quad\le\Pp(x\leftrightarrow y, y\leftrightarrow\text{a mark})\\
 &\quad\le\sum_{z\in G}\Pp_p^G(y\leftrightarrow z)
                \Pp_p^G(z\leftrightarrow x)
                \Pp(z\leftrightarrow\text{a mark})\\
 &\quad\lesssim n^{-1/2}\sum_z\tau(z-y)\tau(x-z).
\end{align*}
\end{proof}

\begin{lemma}[Covariance after exploration]\label{lem:covariance}
Let $y,z$ be vertices of a subgraph $G$ of $\Z^d$. Suppose that
$F_y(\eta)$ depends only on $\cC_\eta^G(y)$ and $Q_z(\eta)$ depends only on $\cC_\eta^G(z)$.
If $M\ge0$ and
\[
 |F_y(\eta)|\le M\ind_{\{|\cC_\eta^G(y)|\ge n\}},\qquad |Q_z(\eta)|\le M,
\]
then
\begin{equation}\label{eq:covariance}
 |\Cov_p^G(F_y(\eta),Q_z(\eta))|\lesssim M^2n^{-1/2}k(y-z).
\end{equation}
\end{lemma}
\begin{proof}
Sample $\eta\sim\Pp_p^G$ and reveal $\cC:=\cC_\eta^G(y)$.
Conditional on $\cC$, the edges with both endpoints outside $\cC$ retain
their product law, since specifying $\cC$ fixes only edges incident to $\cC$.
Resample each edge incident to $\cC$ independently from $\operatorname{Ber}(p)$.
The resulting configuration $\widehat\eta$ has conditional law
$\Pp_p^G$ given $\cC$ and is therefore independent of $\cC$.
Taking expectation over both the original configuration and the
resampling gives
\[
 \Cov_p^G(F_y(\eta),Q_z(\eta))
 =\E\bigl[F_y(\eta)\bigl(Q_z(\eta)-Q_z(\widehat\eta)\bigr)\bigr].
\]
If the cluster of $z$ in $\widehat\eta$ avoids $\cC$, it agrees with
the cluster of $z$ in $\eta$. Indeed, in both configurations every edge
joining this cluster to $\cC$ is closed, and the edges outside $\cC$ are
unchanged. By independence, a union bound over intersection vertices,
and domination by critical percolation on $\Z^d$,
\[
 \begin{aligned}
 |\Cov_p^G(F_y(\eta),Q_z(\eta))|
 &\le 2M^2\sum_{x\in G}
 \Pp_p^G\bigl(|\cC_\eta^G(y)|\ge n,\,x\in\cC_\eta^G(y)\bigr)\tau(x-z)\\
 &\lesssim M^2n^{-1/2}\sum_{x\in\Z^d}H(x-y)\tau(x-z)\\
 &=M^2n^{-1/2}\tau^{*3}(y-z)
 \lesssim M^2n^{-1/2}k(y-z),
 \end{aligned}
\]
where we used \eqref{eq:profile} and \eqref{eq:diagrams}.
\end{proof}

\subsection{Normalized conductance of a finite box}\label{sec:boxes}

For odd integers $3\le h\le L$, set
\[
 \Lambda_{h,L}:=\left(\left(-\frac h2,\frac h2\right)
 \times\left(-\frac L2,\frac L2\right)^{d-1}\right)\cap\Z^d,
 \qquad |\Lambda_{h,L}|=hL^{d-1}.
\]
The box has $h$ sites along $e_1$ and $L$ sites along each transverse
direction $e_2,\ldots,e_d$. We use the cube $\Lambda_L:=\Lambda_{L,L}$
in \Cref{sec:supercritical-lower} and take $h\asymp R$, $L=h^4$
in \Cref{sec:trial-construction}.

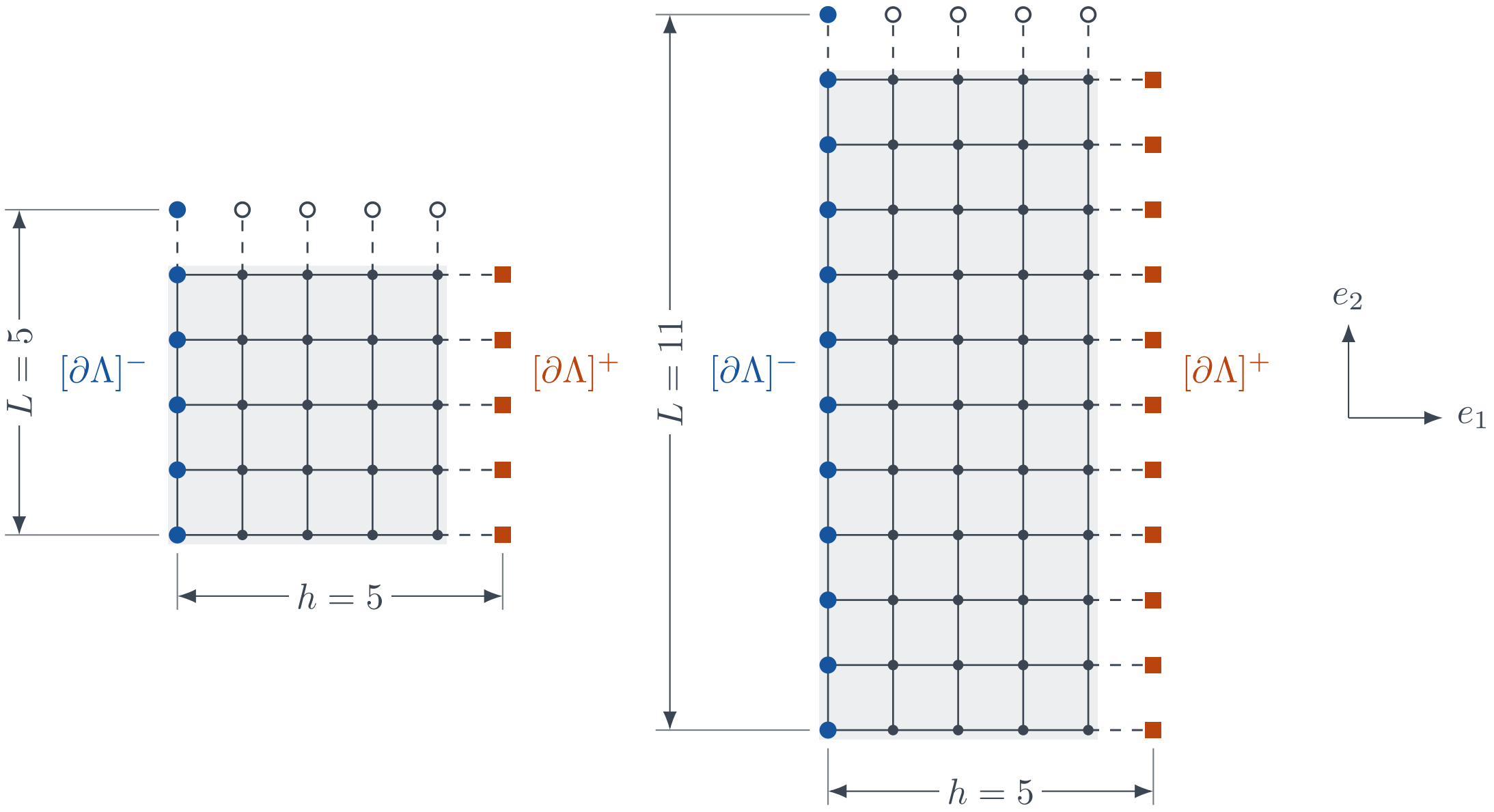
\begin{figure}[htbp]
\centering
\begin{tikzpicture}[x=.63cm,y=.63cm,every node/.style={font=\small}]
 \definecolor{minusface}{RGB}{22,84,157}
 \definecolor{plusface}{RGB}{185,68,13}
 \definecolor{gridink}{RGB}{60,70,82}
 \foreach \side/\offset in {5/0,11/10}{
  \begin{scope}[shift={(\offset,{-\side/2})}]
   \pgfmathtruncatemacro{\lastrow}{\side-1}
   \fill[gridink!9] (-.14,-.14) rectangle (4.14,{\lastrow+.14});
   \foreach \x in {0,...,4}{
    \draw[gridink,line width=.5pt] (\x,0)--(\x,\lastrow);
    \draw[gridink,dashed,line width=.55pt] (\x,\lastrow)--(\x,\side);
   }
   \foreach \y in {0,...,\lastrow}{
    \draw[gridink,line width=.5pt] (0,\y)--(4,\y);
    \draw[gridink,dashed,line width=.55pt] (4,\y)--(5,\y);
    \foreach \x in {1,...,4}
     \fill[gridink] (\x,\y) circle (1.45pt);
    \fill[minusface] (0,\y) circle (2.35pt);
    \fill[plusface] (5,\y) ++(-2.2pt,-2.2pt) rectangle ++(4.4pt,4.4pt);
   }
   \fill[minusface] (0,\side) circle (2.35pt);
   \foreach \x in {1,...,4}
    \draw[gridink,fill=white,line width=.7pt] (\x,\side) circle (1.95pt);
   \node[minusface] at (-1.13,{\side/2}) {$[\partial\Lambda]^-$};
   \node[plusface] at (6.13,{\side/2}) {$[\partial\Lambda]^+$};
   \draw[gridink!70,thin] (-.28,0)--(-2.65,0) (-.28,\side)--(-2.65,\side)
      (0,-.28)--(0,-1.15) (5,-.28)--(5,-1.15);
   \draw[{Latex[length=1.8mm]}-{Latex[length=1.8mm]},gridink]
      (-2.43,0)--node[fill=white,inner sep=2pt,rotate=90] {$L=\side$} (-2.43,\side);
   \draw[{Latex[length=1.8mm]}-{Latex[length=1.8mm]},gridink]
      (0,-.94)--node[fill=white,inner sep=2pt] {$h=5$} (5,-.94);
  \end{scope}
 }
 \draw[-{Latex[length=1.8mm]},gridink] (18,-.7)--(19.45,-.7) node[right] {$e_1$};
 \draw[-{Latex[length=1.8mm]},gridink] (18,-.7)--(18,.75) node[above] {$e_2$};
\end{tikzpicture}
\caption{The square $\Lambda_{5,5}$ (left) and the rectangle $\Lambda_{5,11}$
(right). The horizontal separation $h=5$ of the prescribed faces is
fixed while the vertical extent $L$ increases. Each dimension arrow
includes the last dashed edge to an added vertex. Blue circles mark
the minus face and orange squares the plus face. Hollow circles are free.}
\label{fig:forward-box}
\end{figure}

Write $A+z:=\{x+z:x\in A\}$ for $A\subseteq\Z^d$ and $z\in\Z^d$.
For $\Lambda:=\Lambda_{h,L}+z$, use the graph
of~\cite[(1.31)--(1.40), (3.11)]{GHL} with
\[
 \Lambda^+:=\Lambda\cup\bigcup_{j=1}^d(\Lambda+e_j),\qquad
 E_d^+(\Lambda):=\bigl\{\{x,x+e_j\}:x\in\Lambda,\ 1\le j\le d\bigr\}.
\]
Each undirected edge in $E_d^+(\Lambda)$ determines $(x,j)$ uniquely, so
$|E_d^+(\Lambda)|=d|\Lambda|$.
In this graph each vertex of $\Lambda^+\setminus\Lambda$ has a single
neighbor, which lies in $\Lambda$. Define the two extreme $x_1$-layers of $\Lambda^+$ by
\[
 \begin{aligned}
 [\partial\Lambda]^-&:=\{x\in\Lambda^+:x_1=z_1-(h-1)/2\},\\
 [\partial\Lambda]^+&:=\{x\in\Lambda^+:x_1=z_1+(h+1)/2\},\\
 [\partial\Lambda]^\pm&:=[\partial\Lambda]^-\cup[\partial\Lambda]^+.
 \end{aligned}
\]
We prescribe the potential on $[\partial\Lambda]^\pm$ and leave all
other vertices free. The $h$ layers of $\Lambda$ span $h-1$ steps.
The extra step in direction $e_1$ places the two faces $h$ steps apart.
In particular,
\[
 [\partial\Lambda]^-\cap\Lambda=\Lambda\setminus(\Lambda+e_1),
 \qquad [\partial\Lambda]^+=(\Lambda+e_1)\setminus\Lambda.
\]
The left face contains $L^{d-1}$ vertices of $\Lambda$ and $(d-1)L^{d-2}$
vertices added transversely. The right face consists of the $L^{d-1}$
vertices added in direction $e_1$. In Figure~\ref{fig:forward-box},
$e_1$ points to the right and $e_2$ points up.

Give each edge $e\in E_d^+(\Lambda)$ conductance $\eta(e)$.
The effective conductance $C_{\rm eff}^{\eta}([\partial\Lambda]^-,[\partial\Lambda]^+)$
is the total current from the right face at potential $1$ to the left
face at potential $0$. It equals the reciprocal of the effective
resistance, with value zero when the faces are disconnected. Following
\cite[(3.13)--(3.14)]{GHL}, set
\[
 \begin{aligned}
 a_\eta(\Lambda)&:=\frac{h^2}{|\Lambda|}
 C_{\rm eff}^{\eta}([\partial\Lambda]^-,[\partial\Lambda]^+)
 =\frac{h}{L^{d-1}}C_{\rm eff}^{\eta}([\partial\Lambda]^-,[\partial\Lambda]^+),\\
 a(\Lambda,p)&:=\E_p[a_\eta(\Lambda)].
 \end{aligned}
\]
For the cube $\Lambda_L$, setting $h=L$ gives the factor $L^{2-d}$.
To see the origin of $h^2$, let $v$ take values $0$ and $1$ on the
left and right faces, respectively. Then $u:=hv+\min_{x\in\Lambda}x_1$
equals $x_1$ on both faces and each edge increment is multiplied by $h$.
Dirichlet's principle therefore gives (cf.~\cite[(7.8)--(7.10)]{GHL})
\begin{equation}\label{eq:box-minimum}
 a_\eta(\Lambda)=\frac{1}{|\Lambda|}
 \inf_{\substack{u\in\R^{\Lambda^+}\\
 u(x)=x_1\ \text{on }[\partial\Lambda]^\pm}}
 \ \sum_{\{x,y\}\in E_d^+(\Lambda)}
 \eta(\{x,y\})[u(y)-u(x)]^2.
\end{equation}

We use the cube lower bound of Gu, Hutchcroft, and Li directly and
derive the upper bound for $\Lambda_{h,L}$, uniform in $L$, by integrating their
differential inequality for inhomogeneous percolation.

\begin{prop}[Bounds on normalized conductance]\label{prop:box-energy}
For $d\ge11$, the following estimates hold with constants depending only on $d$.
\begin{enumerate}[label=\textup{(\roman*)}]
\item\label{item:cube}
For $\pc<p\le1$ and all sufficiently large odd $L$ depending on $d,p$,
\[
 a(\Lambda_L,p)\gtrsim(p-\pc)^3.
\]
\item\label{item:rectangle}
There exists $a_0\in(0,1]$ depending only on $d$ such that, for all
sufficiently large odd $h$, all odd $L\ge h$ and $0\le p\le\pc+a_0h^{-2}$,
\[
 a(\Lambda_{h,L},p)\lesssim h^{-6}.
\]
\end{enumerate}
\end{prop}

\begin{proof}
Part~\ref{item:cube} is the finite-box bound~(10.10) in the proof
of~\cite[Proposition~10.1]{GHL}.

For part~\ref{item:rectangle}, take $a_0:=\tfrac12\min\{1,c_*(d,1/2)\}$
with $c_*$ from~\cite[Proposition~6.3]{GHL}. By monotonicity it suffices
to consider $q:=\pc+a_0h^{-2}$. We keep $h$ fixed and enlarge only
the transverse directions. For an odd integer $k\ge1$, put
\[
 L':=kL,\qquad \Lambda':=\Lambda_{h,L'}.
\]
Partition $\Lambda'$ into $k^{d-1}$ transverse translates $B$ of
$\Lambda_{h,L}$. Since $[\partial B]^\pm=B^+\cap[\partial\Lambda']^\pm$,
a minimizer on $(\Lambda')^+$ restricts to an admissible function on
each $B^+$. The sets $B^+$ may overlap. Assigning $\{x,x+e_j\}$ to the
unique $B$ containing $x$ gives $E_d^+(\Lambda')=\bigsqcup_B E_d^+(B)$.
By~\eqref{eq:box-minimum} and translation invariance,
\[
 \begin{aligned}
 a_\eta(\Lambda')&\ge\sum_B\frac{|B|}{|\Lambda'|}a_\eta(B)
 =\frac1{k^{d-1}}\sum_B a_\eta(B),\\
 a(\Lambda_{h,L},q)&\le\E_q[a_\eta(\Lambda')]=a(\Lambda',q).
 \end{aligned}
\]
It therefore suffices to obtain a bound uniform in $L'$ for $L'$
arbitrarily large compared with $h$.

For $0\le s\le q$, open each $e\in E_d^+(\Lambda')$ independently
with probability $s$ if both endpoints lie in
\[
 \left\{x\in\Lambda':
 \min\left\{x_1+\frac{h-1}{2},\frac{h+1}{2}-x_1\right\}
 \ge \left\lfloor\frac h4\right\rfloor+1\right\}
\]
and with probability $q$ otherwise. Here the $\ell^\infty$ distance to
$[\partial\Lambda']^\pm$ must exceed $h/4$, as in~\cite[(6.2)]{GHL} with
$\delta=1/2$. Set $A(s):=\E[a_\eta(\Lambda')]$ under this law. We follow the text preceding
\cite[(6.3)]{GHL}, with $s$ in the bulk and $q$ outside; in version~1
of~\cite{GHL} the display~(6.3) interchanges the two parameters, while
the text before it and the proof of~\cite[Proposition~6.2]{GHL} use the
present convention.
Then $A(q)=a(\Lambda',q)$ and $A(0)=0$, since at $s=0$ all edges
from $x_1=0$ to $x_1=1$ in $E_d^+(\Lambda')$ are closed.

Write $t_+:=\max\{t,0\}$. By~\cite[Proposition~6.2, (6.6), and Lemma~6.4, (6.9)]{GHL},
monotonicity of $A$ and $1-q\gtrsim1$,
\[
 A'(s)\lesssim
 \frac{\sqrt{A(q)}}{h\sqrt{s}}\exp\!\left(-ch\sqrt{(\pc-s)_+}\right)
 \qquad(0<s\le q),
\]
uniformly in $L'$. Since $A$ is a polynomial, integrating over
$(0,\pc/2)$, $(\pc/2,\pc)$ and $(\pc,q)$ gives
\[
 A(q)\lesssim\frac{\sqrt{A(q)}}h
 \left(e^{-ch}+\int_0^\infty 2t e^{-cht}\,\dd t+q-\pc\right)
 \lesssim h^{-3}\sqrt{A(q)},
\]
where we used $t:=\sqrt{\pc-s}$ in the middle integral.
Thus $a(\Lambda_{h,L},q)\le a(\Lambda',q)=A(q)\lesssim h^{-6}$.
\end{proof}

\section{Proof of \texorpdfstring{\Cref{lem:lower-bound}}{Lemma 1.6} (lower bounds)}\label{sec:lower}

Throughout this section $d\ge11$. For \Cref{lem:lower-bound}\ref{item:lower-window}
we join two finite clusters and compare the corrected coordinate
$x_1+f(\theta_x\eta)$ before and after the change. For
part~\ref{item:lower-super} we use the conductance bound in
\Cref{prop:box-energy}\ref{item:cube}.

\subsection{The near-critical lower bound}\label{sec:proof-lower}

Let $c_0$ be as in \Cref{lem:static} and let $n_0$ be a sufficiently
large integer depending only on $d$, to be fixed below.
Throughout this subsection $\pc/2\le p\le\pc$, $n\ge n_0$ is an integer,
$(\pc-p)\sqrt n\le c_0$ and $R:=n^{1/4}$. It suffices to show that every
$f\in\operatorname{Dom}(I_p)$ satisfies
\begin{equation}\label{eq:scale}
 I_p(f)+n^2J_p(f)\gtrsim\sqrt n.
\end{equation}

The correction $\bar x_1(\cC)-x_1$ makes the corrected coordinate
constant on a finite cluster $\cC$. Two clusters can have distant
barycenters even when they lie close together. We use $I_p(f)$ to
control the cost of joining them and $J_p(f)$ to control increments
along the resulting open path.

In outline, we take two good clusters (\Cref{def:good-cluster})
containing points $a$ and $a\pm Ke_1$, and let $U$ be the centered
displacement of their barycenters (\Cref{def:centering}). Under the
measure $\mathcal V$ of \Cref{def:pair-measure}, \Cref{lem:pair} and a
reversal argument give
$\int U\,y_1\,\dd\mathcal V=\int U^2\,\dd\mathcal V\asymp n^{-1/2}$.
Replacing $y_1$ by the corrected displacement
$y_1+f(\theta_y\eta)-f(\eta)$ changes the left side by at most
$2\|\widehat U\|_{L^2(\pi_p)}\Var_p(f(\eta))^{1/2}\lesssim n^{-3/4}\Var_p(f(\eta))^{1/2}$.
By Cauchy--Schwarz and \Cref{prop:comparison}, which opens a corridor
between the two clusters, the new integral is at most of order
$n^{-1/4}\bigl(n^{-1}I_p(f)+nJ_p(f)\bigr)^{1/2}$. Comparing the two
sides gives~\eqref{eq:scale}, since $\Var_p(f(\eta))\le I_p(f)$.

\begin{samepage}
\begin{definition}[Good clusters]
Fix $A_0,B_0,L_0\ge1$.\label{def:good-cluster} A finite cluster $\cC$ is \textbf{good} if
\begin{equation}\label{eq:good}
 n\le |\cC|\le A_0n,\qquad
 \diam_{\rm int}\cC\le B_0\sqrt n,\qquad
 \diam_{\rm ext}\cC\le L_0R.
\end{equation}
Set $p_{\text{good}}:=\Pp_p(\cC_\eta(0)\text{ is good})$.
For $p_{\text{good}}>0$, define the conditional law $\nu$ by
\[
 \nu(\mathcal S):=\Pp_p(\cC_\eta(0)\in\mathcal S\mid\cC_\eta(0)\text{ is good})
\]
for every collection $\mathcal S$ of finite clusters containing the origin.
\end{definition}
\end{samepage}

For $z\in\Z^d$, define the translation of $\cC$ by
\[
 \cC+z:=\bigl(\{x+z:x\in\cC\},
 \{\{x+z,y+z\}:\{x,y\}\in E(\cC)\}\bigr),
\]
where $E(\cC)$ is the edge set of $\cC$. Then
$\cC_{\theta_z\eta}(x)=\cC_\eta(x+z)-z$.

\begin{lemma}[Properties of good clusters]\label{lem:good-clusters}
For sufficiently large $A_0,B_0,L_0$ depending only on $d$,
$p_{\text{good}}\asymp n^{-1/2}$. If $\cC\sim\nu$ and, given
$\cC$, we draw $u\sim\cC$, then
\begin{equation}\label{eq:reroot}
 \cC-u\sim\nu.
\end{equation}
Moreover, with $H=\tau*\tau$ and constants $C_1,c_1>0$ depending only on $d$,
\begin{equation}\label{eq:good-profile}
 \Pp_{\cC\sim\nu}(z\in \cC)\le C_1H(z)\qquad(z\in\Z^d)
\end{equation}
and
\begin{equation}\label{eq:spread}
 \E_{\cC\sim\nu}\Var_{u\sim\cC}(u_1)\ge c_1R^2.
\end{equation}
\end{lemma}

\begin{proof}
In either metric the diameter is at most twice the radius from $0$.
Thus \Cref{lem:static} gives
\[
 0\le\Pp_p(|\cC_\eta(0)|\ge n)-p_{\text{good}}
 \lesssim n^{-1/2}(A_0^{-1/2}+B_0^{-1}+L_0^{-2}).
\]
Since $\Pp_p(|\cC_\eta(0)|\ge n)\asymp n^{-1/2}$, choosing $A_0,B_0,L_0$
sufficiently large gives the claimed estimate on $p_{\text{good}}$.

For any bounded function $F$ on finite clusters containing the origin, apply
\Cref{lem:cluster-average} to
$g(\eta,x):=\ind_{\{\cC_\eta(x)\text{ is good}\}}F(\cC_\eta(x)-x)$, taken to be
zero when $\cC_\eta(x)$ is not good. Dividing by $p_{\text{good}}$ gives
\[
 \E_{\cC\sim\nu}[F(\cC)]=\E_{\cC\sim\nu}\E_{u\sim\cC}[F(\cC-u)],
\]
which proves \eqref{eq:reroot}. By \Cref{lem:profile},
\[
 \Pp_{\cC\sim\nu}(z\in \cC)
 \le \frac{\Pp_p(z\in\cC_\eta(0),\,|\cC_\eta(0)|\ge n)}{p_{\text{good}}}\lesssim H(z).
\]

Finally, sample $\cC\sim\nu$ and, given $\cC$, draw $u,w\sim\cC$
independently with replacement. Conditional on $\cC,u$, the vertex
$w-u$ is uniform in $\cC-u$. Hence \eqref{eq:reroot} and coordinate symmetry give
\[
 \begin{aligned}
 2\E_{\cC\sim\nu}\Var_{u\sim\cC}(u_1)
 &=\E_{\cC\sim\nu}\E_{u,w\sim\cC}[(w_1-u_1)^2]\\
 &=\E_{\cC\sim\nu}\E_{u\sim\cC}[u_1^2]
 =\frac1d\E_{\cC\sim\nu}\E_{u\sim\cC}[|u|^2].
 \end{aligned}
\]
For $s\ge1$, since $|\cC|\ge n$, \eqref{eq:good-profile} and
\eqref{eq:diagrams} give
\[
 \Pp_{\substack{\cC\sim\nu\\u\sim\cC}}(|u|\le s)
 \le\frac1n\sum_{|z|\le s}\Pp_{\cC\sim\nu}(z\in \cC)
 \lesssim\frac{s^4}{n}.
\]
Taking $s:=\gamma R$ for sufficiently small fixed $\gamma>0$ makes this
probability at most $1/2$ for all sufficiently large $n$, proving
\eqref{eq:spread}.
\end{proof}

Fix $A_0,B_0,L_0,C_1,c_1$ as in \Cref{lem:good-clusters}.

Write $d_1(x,y):=\|x-y\|_1$ for lattice distance and set
$d_1(A,B):=\min_{x\in A,\,y\in B}d_1(x,y)$ for nonempty vertex sets
$A,B\subseteq\Z^d$. For a finite cluster $\cA$ and $a\in\cA$, the
event $\{\cC_\eta(a)=\cA\}$ prescribes the states of all edges incident to
$\cA$, with precisely the edges of $\cA$ open. Two clusters at lattice
distance at least two have disjoint sets of incident edges. Thus for
finite clusters $\cA,\cB$ with $a\in\cA$ and $b\in\cB$,
\begin{equation}\label{eq:certificate}
 \Pp_p(\cC_\eta(a)=\cA,\cC_\eta(b)=\cB)=\Pp_p(\cC_\eta(a)=\cA)\Pp_p(\cC_\eta(b)=\cB)
 \qquad\text{if }d_1(\cA,\cB)\ge2.
\end{equation}

To bound the probability of intersection or adjacency in \Cref{lem:separation}, set
\[
 \varepsilon:=\frac{c_1}{4(2L_0+1)^2},\qquad
 K:=\min\left\{j\in\mathbb N:j\ge2,\quad
 C_1^2\sum_{\|z\|_1\le1}\tau^{*4}(je_1+z)\le\varepsilon\right\}.
\]
Since $\tau^{*4}(x)\lesssim(1+|x|)^{8-d}$ by~\eqref{eq:diagrams},
we can fix $K$ independently of $n$. Take $n_0$ large enough
that \Cref{lem:good-clusters} holds and $K\le R$ for all $n\ge n_0$.
For a fixed sign $s\in\{-1,1\}$ set $\delta:=sK e_1$.
We write $\delta\sim\plusminus K e_1$ for a uniform choice of sign, with
\[
 \E_{\delta\sim\plusminus K e_1}[F(\delta)]
 :=\tfrac12\bigl(F(K e_1)+F(-K e_1)\bigr).
\]

\begin{definition}[Corridor]\label{def:corridor}
For $a\in\Z^d$ and $\delta=\plusminus K e_1$, set $b:=a+\delta$.
Define the \textbf{corridor} from $a$ to $b$ to be the oriented path
\[
 P(a,\delta):=\bigl(a+j\delta/K\bigr)_{j=0}^K.
\]
We write $P:=P(a,\delta)$ and identify $P$ with its vertex set in
set operations. Its set of undirected edges is
\[
 E(P):=\bigl\{\{a+j\delta/K,a+(j+1)\delta/K\}:j=0,\ldots,K-1\bigr\}.
\]
In sums over $P$ we count both orientations, with
$\sum_P:=\sum_{a\in\Z^d}\sum_{\delta=\plusminus K e_1}$.

In the configuration $\eta$, write $\cC_\eta(a)$ and $\cC_\eta(b)$ for the endpoint
clusters. We use the corridor on the event
\[
 \mathcal E_P:=\{\eta:\cC_\eta(a),\cC_\eta(b)\text{ are good and }d_1(\cC_\eta(a),\cC_\eta(b))\ge2\}.
\]
For every $\eta$ define the modified configuration $\Psi_P\eta$ by
\[
 (\Psi_P\eta)(e):=
 \begin{cases}
 1,&e\in E(P),\\
 0,&e\notin E(P),\quad e\cap\bigl(P\setminus(\cC_\eta(a)\cup\cC_\eta(b))\bigr)\ne\varnothing,\\
 \eta(e),&\text{otherwise}.
 \end{cases}
\]
\end{definition}

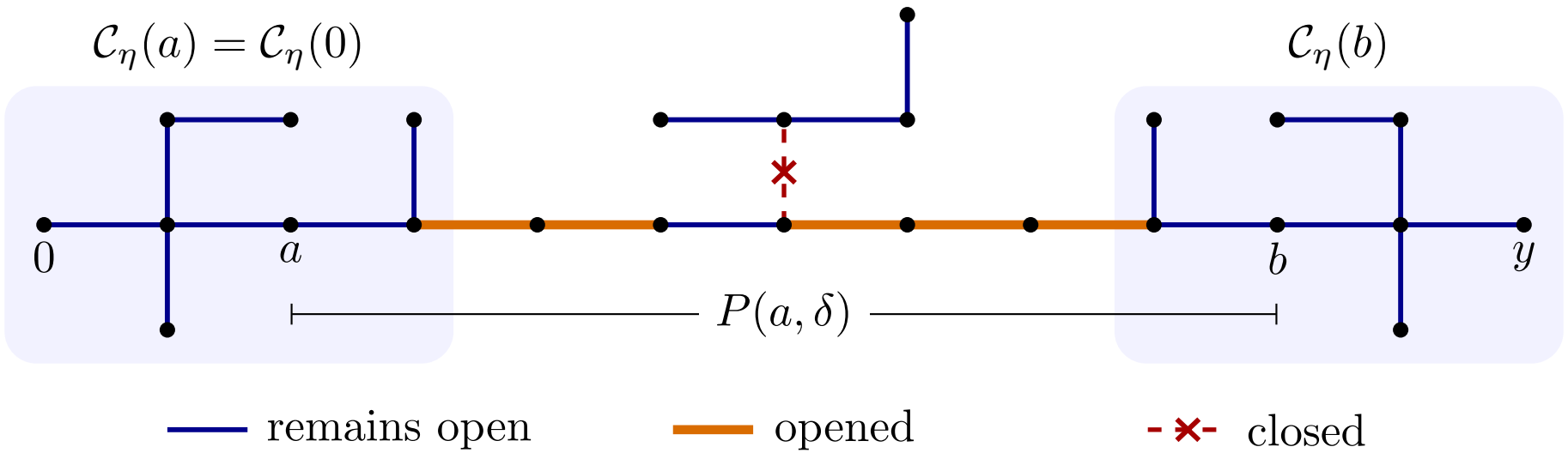
\begin{figure}[htbp]
\centering
\begin{tikzpicture}[x=.95cm,y=.81cm,every node/.style={font=\small},
  kept/.style={draw=blue!55!black,line width=1.1pt},
  opened/.style={draw=orange!85!black,line width=2pt},
  closed/.style={draw=red!65!black,dashed,line width=1pt}]
 \fill[blue!5,rounded corners=7pt] (-.32,-1.32) rectangle (3.32,1.32);
 \fill[blue!5,rounded corners=7pt] (8.68,-1.32) rectangle (12.32,1.32);
 \node at (1.5,1.7) {$\cC_\eta(a)=\cC_\eta(0)$};
 \node at (10.5,1.7) {$\cC_\eta(b)$};
 \draw[kept] (0,0)--(3,0)--(3,1)
             (1,-1)--(1,1)--(2,1)
             (9,1)--(9,0)--(12,0)
             (11,-1)--(11,1)--(10,1)
             (5,0)--(6,0)
             (5,1)--(7,1)--(7,2);
 \draw[opened] (3,0)--(5,0) (6,0)--(9,0);
 \draw[closed] (6,0)--(6,1);
 \draw[red!65!black,line width=1.1pt]
   (5.91,.40)--(6.09,.60) (5.91,.60)--(6.09,.40);
 \foreach \x in {0,...,12} \fill (\x,0) circle (1.7pt);
 \foreach \x/\y in {1/-1,1/1,2/1,3/1,9/1,11/-1,11/1,10/1,5/1,6/1,7/1,7/2}
   \fill (\x,\y) circle (1.7pt);
 \node[below] at (0,0) {$0$};
 \node[below] at (2,0) {$a$};
 \node[below] at (10,0) {$b$};
 \node[below] at (12,0) {$y$};
 \draw[|-|] (2,-.85)--node[fill=white] {$P(a,\delta)$} (10,-.85);
 \draw[kept] (1,-1.95)--(1.65,-1.95) node[right,black] {remains open};
 \draw[opened] (5.1,-1.95)--(5.75,-1.95) node[right,black] {opened};
 \draw[closed] (8.95,-1.95)--(9.6,-1.95) node[right,black] {closed};
 \draw[red!65!black,line width=1.1pt]
   (9.185,-2.05)--(9.365,-1.85) (9.185,-1.85)--(9.365,-2.05);
\end{tikzpicture}
\caption{The shaded clusters $\cC_\eta(a)=\cC_\eta(0)$ and $\cC_\eta(b)$ contain $0$ and
$y$, respectively. Opening the corridor joins them. Closing the
crossed edge keeps the upper branch out of the merged cluster.}
\label{fig:corridor}
\end{figure}

All open edges of $\cC_\eta(a)$ and $\cC_\eta(b)$ are preserved. Each edge
leaving $\cC_\eta(a)\cup\cC_\eta(b)\cup P$ was already closed at an endpoint
in $\cC_\eta(a)\cup\cC_\eta(b)$ or is closed by the second rule. Thus the merged cluster has
vertex set exactly $\cC_\eta(a)\cup\cC_\eta(b)\cup P$ (Figure~\ref{fig:corridor}).
For $x\in\cC_\eta(a)$ and $y\in\cC_\eta(b)$ the path through $a$ and $b$ uses at
most $K$ edges outside the two clusters. On $\mathcal E_P$,
\eqref{eq:good} therefore gives
\[
 2n\le|\cC_{\Psi_P\eta}(a)|\le 2A_0n+K-1\le(2A_0+1)n,\qquad
 \dist_{\cC_{\Psi_P\eta}(a)}(x,y)\le 2B_0\sqrt n+K.
\]

\begin{samepage}
\begin{definition}[The pair measure $\mathcal V$]
Sample $\eta\sim\Pp_p$.\label{def:pair-measure} Given $\eta$, draw
$a\sim\cC_\eta(0)$ and $\delta\sim\plusminus K e_1$ independently.
Given $\eta,a,\delta$, set $b:=a+\delta$ and draw $y\sim\cC_\eta(b)$.
All clusters are almost surely finite by~\eqref{eq:cluster-tail}.
Restrict this law to $\mathcal E_{P(a,\delta)}$ without renormalizing.
For every nonnegative measurable $F(\eta,a,\delta,y)$, set
\begin{equation}\label{eq:Vn}
 \begin{aligned}
 &\int F(\eta,a,\delta,y)\,\dd\mathcal V(\eta,a,\delta,y)\\
 &\quad:=\E_p\E_{a\sim\cC_\eta(0),\,\delta\sim\plusminus K e_1}
 \E_{y\sim\cC_\eta(a+\delta)}\!\bigl[
 \ind_{\mathcal E_{P(a,\delta)}}(\eta)F(\eta,a,\delta,y)\bigr].
 \end{aligned}
\end{equation}
For $f\in L^2(\pi_p)$ define the corrected displacement and its
second moment under $\mathcal V$ by
\begin{equation}\label{eq:Bn}
 \begin{aligned}
 D_f(\eta,y)&:=y_1+f(\theta_y\eta)-f(\eta)\qquad(y\in\Z^d),\\
 \mathsf B(f)&:=\int D_f(\eta,y)^2\,\dd\mathcal V(\eta,a,\delta,y).
 \end{aligned}
\end{equation}
\end{definition}
\end{samepage}

For fixed $\eta$, each retained triple $(a,\delta,y)$ has weight
$1/(2|\cC_\eta(0)|\,|\cC_\eta(a+\delta)|)$. Replacing $(\eta,a,\delta,y)$ by
$(\theta_y\eta,b-y,-\delta,-y)$ is an involution. It exchanges
the two clusters up to translation by $-y$, preserving the weight
and the restriction. For each fixed triple, $\theta_y$ preserves
$\Pp_p$, so summing over triples proves reversal invariance of
$\mathcal V$. In particular, both $\eta$ and $\theta_y\eta$ have
marginals dominated by $\Pp_p$. Since $|y|\le 2L_0R+K$ on the
retained samples, $\mathsf B(f)<\infty$.

\begin{definition}[Independent clusters and marks]\label{def:independent-pair}
Write $\cC,\cC'\sim\nu$ for two independent draws from $\nu$.
Let $\Pp_{\cC,\cC'\sim\nu}$ and $\E_{\cC,\cC'\sim\nu}$ denote probability
and expectation under $\nu\otimes\nu$. Given $\cC,\cC'$, draw
$u\sim\cC$, $v\sim\cC'$ and $\delta\sim\plusminus K e_1$
independently. Place the marks at $0$ and $\delta$ by setting
\[
 \cA:=\cC-u,\qquad \cB:=\cC'-v+\delta.
\]
For any function $F$ of $u,v,\delta$, the conditional average is
\[
 \E_{u\sim\cC,\,v\sim\cC',\,\delta\sim\plusminus K e_1}F(u,v,\delta)
 :=\frac{1}{2|\cC|\,|\cC'|}
 \sum_{u\in\cC}\sum_{v\in\cC'}\sum_{\delta=\plusminus K e_1}F(u,v,\delta).
\]

Let $\Phi(\cA,\cB)$ be a real-valued function of two good clusters,
invariant under common translations. Set $\Phi(\cA,\cB):=0$ if either
cluster is not good.
For a configuration $\eta$ with $\cC_\eta(0)$ good, define
\begin{equation}\label{eq:hat-Phi}
 \widehat{\Phi}(\eta):=
 \E_{a\sim\cC_\eta(0),\,\delta\sim\plusminus K e_1}\!\left[
 \ind_{\mathcal E_{P(a,\delta)}}(\eta)\,
 \Phi(\cC_\eta(0),\cC_\eta(a+\delta))\right].
\end{equation}
Set $\widehat{\Phi}(\eta):=0$ otherwise.
\end{definition}

For fixed $n,K$, the diameter bounds and $|b-a|=K$ allow only
finitely many pairs up to common translation. Hence
$\Phi(\cC_\eta(0),\cC_\eta(a+\delta))$ is bounded on the support of
$\mathcal V$. Summing over $y$ in~\eqref{eq:Vn} gives, for
$g\in L^2(\pi_p)$,
\[
 \int g(\eta)\Phi(\cC_\eta(0),\cC_\eta(a+\delta))\,\dd\mathcal V(\eta,a,\delta,y)
 =\E_p[g(\eta)\widehat{\Phi}(\eta)].
\]

Fix a good cluster $\cC$ containing $0$. Under $\Pp_p$ condition
only on $\cC_\eta(0)=\cC$. In~\eqref{eq:hat-Phi}, insert
$1=\sum_{y\in\cC_\eta(b)}|\cC_\eta(b)|^{-1}$ and set
\[
 u:=a,\qquad \cC':=\cC_\eta(b)-y,\qquad v:=b-y.
\]
Then $0,v\in\cC'$. For fixed $\delta$ the change of variables is one-to-one, with inverse
\[
 a=u,\qquad b=u+\delta,\qquad y=b-v,\qquad \cC_\eta(b)=\cC'+y.
\]
Translating both clusters by $-u$ gives
\[
 \begin{aligned}
 \Phi(\cC_\eta(0),\cC_\eta(a+\delta))
 &=\Phi(\cC-u,\cC'-v+\delta)=\Phi(\cA,\cB),\\
 d_1(\cC_\eta(0),\cC_\eta(a+\delta))
 &=d_1(\cC-u,\cC'-v+\delta)=d_1(\cA,\cB).
 \end{aligned}
\]

For good $\cC'\ni0$, $u\in\cC$, $v\in\cC'$ and $\delta=\plusminus K e_1$,
the conditional weight is
\[
 \underbrace{\frac1{|\cC|}}_{a=u}\,
 \underbrace{\frac12}_{\text{sign of }\delta}\,
 \Pp_p(\cC_\eta(b)=\cC'+y\mid\cC_\eta(0)=\cC)\,
 \underbrace{\frac1{|\cC'|}}_{y=b-v}\,
 \ind_{\{d_1(\cA,\cB)\ge2\}}.
\]
Before restriction to $\mathcal E_{P(a,\delta)}$, $a,\delta$ are independent
of the remaining edges given $\cC_\eta(0)$. On the prescribed event,
$|\cC_\eta(b)|=|\cC'|$.
For $d_1(\cA,\cB)\ge2$, the two prescribed clusters have disjoint
sets of incident edges. By~\eqref{eq:certificate} and translation by $-y$,
\[
 \begin{aligned}
 \Pp_p(\cC_\eta(b)=\cC'+y\mid\cC_\eta(0)=\cC)
 &=\Pp_p(\cC_\eta(b)=\cC'+y)=\Pp_p(\cC_\eta(v)=\cC')\\
 &=\Pp_p(\cC_\eta(0)=\cC')=p_{\text{good}}\nu(\{\cC'\}).
 \end{aligned}
\]
Indeed, $\{\cC_\eta(v)=\cC'\}=\{\cC_\eta(0)=\cC'\}$ since $0,v\in\cC'$. For $d_1(\cA,\cB)<2$ the weight is zero.
Summing over all good $\cC'$ containing $0$ and all marks and signs gives
\begin{equation}\label{eq:transfer}
 \begin{aligned}
 &\E_p[\widehat{\Phi}(\eta)\mid\cC_\eta(0)=\cC]\\
 &\quad=\sum_{\cC'}\sum_{\substack{u\in\cC,\,v\in\cC'\\
                 \delta=\plusminus K e_1}}
 \frac{p_{\text{good}}\nu(\{\cC'\})}{2|\cC|\,|\cC'|}
 \ind_{\{d_1(\cA,\cB)\ge2\}}\Phi(\cA,\cB)\\
 &\quad=p_{\text{good}}\,\E_{\cC'\sim\nu}
 \E_{u\sim\cC,\,v\sim\cC',\,\delta\sim\plusminus K e_1}
 [\ind_{\{d_1(\cA,\cB)\ge2\}}\Phi(\cA,\cB)].
 \end{aligned}
\end{equation}

For each good $\cC\ni0$, $\Pp_p(\cC_\eta(0)=\cC)=p_{\text{good}}\nu(\{\cC\})$.
Since $\widehat{\Phi}(\eta)=0$ unless $\cC_\eta(0)$ is good, taking $g(\eta):=1$
and averaging~\eqref{eq:transfer} gives
\begin{equation}\label{eq:transfer-total}
 \begin{aligned}
 &\int\Phi(\cC_\eta(0),\cC_\eta(a+\delta))\,\dd\mathcal V(\eta,a,\delta,y)
 =\E_p[\widehat{\Phi}(\eta)] \\
 &\quad=\sum_{\cC}p_{\text{good}}\nu(\{\cC\})\,
 \E_p[\widehat{\Phi}(\eta)\mid\cC_\eta(0)=\cC]\\
 &\quad=p_{\text{good}}^2\E_{\cC,\cC'\sim\nu}
 \E_{u\sim\cC,\,v\sim\cC',\,\delta\sim\plusminus K e_1}
 [\ind_{\{d_1(\cA,\cB)\ge2\}}\Phi(\cA,\cB)].
 \end{aligned}
\end{equation}

In both identities the separation indicator stays inside the average,
with no division by the probability of separation.

\begin{lemma}[Separation of two independent clusters]\label{lem:separation}
Under the joint sampling of \Cref{def:independent-pair}, the probability
that the translated clusters intersect or are adjacent satisfies
\begin{equation}\label{eq:reject}
 \Pp_{\substack{\cC,\cC'\sim\nu\\
 u\sim\cC,\,v\sim\cC',\,\delta\sim\plusminus K e_1}}
 \bigl(d_1(\cC-u,\cC'-v+\delta)<2\bigr)\le\varepsilon.
\end{equation}
The same bound holds for either fixed choice of $\delta$.
\end{lemma}
\begin{proof}
Fix $\delta=\plusminus K e_1$. By~\eqref{eq:reroot}, $\cC-u$ and
$\cC'-v$ are independent with law $\nu$. Thus
\[
 \Pp_{\substack{\cC,\cC'\sim\nu\\u\sim\cC,\,v\sim\cC'}}
 \bigl(d_1(\cC-u,\cC'-v+\delta)<2\bigr)
 =\Pp_{\cC,\cC'\sim\nu}\bigl(d_1(\cC,\cC'+\delta)<2\bigr).
\]
On the event on the right, some $x\in\cC$ and $x+z\in\cC'+\delta$
satisfy $\|z\|_1\le1$. By independence and~\eqref{eq:good-profile},
\[
 \begin{aligned}
 &\Pp_{\cC,\cC'\sim\nu}\bigl(d_1(\cC,\cC'+\delta)<2\bigr)\\
 &\quad\le\sum_{\|z\|_1\le1}\sum_{x\in\Z^d}
 \Pp_{\cC\sim\nu}(x\in\cC)\,\Pp_{\cC'\sim\nu}(x+z-\delta\in\cC')\\
 &\quad\le C_1^2\sum_{\|z\|_1\le1}\sum_{x\in\Z^d}H(x)H(x+z-\delta)
 =C_1^2\sum_{\|z\|_1\le1}\tau^{*4}(\delta-z)\le\varepsilon.
 \end{aligned}
\]
Here $H$ is even and $H*H=\tau^{*4}$. The last inequality follows
from the choice of $K$ for both signs of $\delta$ by symmetry.
Averaging over the two signs gives~\eqref{eq:reject}.
\end{proof}

To make the inner average in~\eqref{eq:transfer} vanish, we subtract
the mean barycenter displacement over the separated choices of
$u,v,\delta$ for each fixed pair of clusters.

\begin{samepage}
\begin{definition}[Centering the barycenter displacement]\label{def:centering}
For two finite clusters $\cA,\cB$, set
\[
 \Delta(\cA,\cB):=\bar x_1(\cB)-\bar x_1(\cA).
\]
Fix two good clusters $\cC,\cC'$, which need not contain $0$.
For these fixed clusters, sample $u,v,\delta$ and form $\cA,\cB$
as in \Cref{def:independent-pair}. Define
\[
 \kappa(\cC,\cC'):=
 \frac{\E_{u\sim\cC,\,v\sim\cC',\,\delta\sim\plusminus K e_1}
 [\ind_{\{d_1(\cA,\cB)\ge2\}}\Delta(\cA,\cB)]}
 {\Pp_{u\sim\cC,\,v\sim\cC',\,\delta\sim\plusminus K e_1}
 (d_1(\cA,\cB)\ge2)}.
\]
The denominator is positive for every fixed pair. Indeed, take
$\delta=K e_1$, choose $u$ maximizing $u_1$ in $\cC$ and $v$
minimizing $v_1$ in $\cC'$. Then $\cA\subseteq\{x:x_1\le0\}$ and
$\cB\subseteq\{x:x_1\ge K\}$. Since $K\ge2$, this choice alone
contributes $1/(2|\cC|\,|\cC'|)$ to the denominator.

For good clusters $\cA,\cB$, set
\[
 U(\cA,\cB):=\Delta(\cA,\cB)-\kappa(\cA,\cB).
\]
If either cluster is not good, set $\kappa(\cA,\cB):=0$ and $U(\cA,\cB):=0$.
\end{definition}
\end{samepage}

Translating a cluster and its mark by the same vector leaves their
difference unchanged. Thus, by changing variables in both averages,
\[
 \kappa(\cC+s,\cC'+t)=\kappa(\cC,\cC')\qquad(s,t\in\Z^d).
\]
In particular, $\kappa(\cA,\cB)=\kappa(\cC,\cC')$ for every $u,v,\delta$.
For each fixed pair $\cC,\cC'$ this gives
\begin{equation}\label{eq:pair-center}
 \begin{aligned}
 &\E_{u\sim\cC,\,v\sim\cC',\,\delta\sim\plusminus K e_1}
   [\ind_{\{d_1(\cA,\cB)\ge2\}}U(\cA,\cB)]\\
 &\quad=\E_{u\sim\cC,\,v\sim\cC',\,\delta\sim\plusminus K e_1}
   [\ind_{\{d_1(\cA,\cB)\ge2\}}\Delta(\cA,\cB)]\\
 &\qquad-\kappa(\cC,\cC')\,
 \Pp_{u\sim\cC,\,v\sim\cC',\,\delta\sim\plusminus K e_1}
   (d_1(\cA,\cB)\ge2)=0.
 \end{aligned}
\end{equation}
Exchanging $(\cC,u)$ and $(\cC',v)$ and negating $\delta$ replaces
$(\cA,\cB)$ by $(\cB-\delta,\cA-\delta)$. This preserves the weight
and the separation event and negates $\Delta$. Hence
\[
 \kappa(\cC',\cC)=-\kappa(\cC,\cC'),\qquad
 U(\cB,\cA)=-U(\cA,\cB).
\]
Both $\Delta$ and $U$ are invariant under common translations.

Set $M:=(2L_0+1)R$. Each barycenter is within $L_0R$ of its mark.
For the placements of $\cA,\cB$ above and for
$(\cA,\cB)=(\cC_\eta(0),\cC_\eta(a+\delta))$ under $\mathcal V$,
\[
 |\Delta(\cA,\cB)|\le2L_0R+K\le M,\qquad
 |\kappa(\cA,\cB)|\le M,\qquad |U(\cA,\cB)|\le2M,
\]
where the second bound follows by averaging over separated placements.
Taking $\Phi(\cA,\cB):=U(\cA,\cB)$ in~\eqref{eq:hat-Phi} gives, for
$\cC_\eta(0)$ good,
\[
 \widehat U(\eta):=\widehat{\Phi}(\eta)=\frac{1}{2|\cC_\eta(0)|}
 \sum_{a\in\cC_\eta(0)}\sum_{\delta=\plusminus K e_1}
 \ind_{\mathcal E_{P(a,\delta)}}(\eta)\,
 U(\cC_\eta(0),\cC_\eta(a+\delta)).
\]
Otherwise set $\widehat U(\eta):=0$.

\begin{lemma}\label{lem:pair}
For $n\ge n_0$,
\[
 \int U(\cC_\eta(0),\cC_\eta(a+\delta))^2\,\dd\mathcal V(\eta,a,\delta,y)
 \asymp n^{-1/2},
\]
\[
 \E_p[\widehat U(\eta)\mid\cC_\eta(0)]=0,\qquad
 \|\widehat U\|_{L^2(\pi_p)}^2\lesssim n^{-3/2}.
\]
\end{lemma}
\begin{proof}
Fix $\cC,\cC'$ and $\delta$ in \Cref{def:independent-pair}.
Before imposing separation,
\[
 U(\cA,\cB)=u_1-v_1+\delta_1+\bar x_1(\cC')-\bar x_1(\cC)
              -\kappa(\cC,\cC').
\]
Since $u$ and $v$ are independent and $\kappa(\cC,\cC')$ is fixed,
\[
 \begin{aligned}
 \E_{u\sim\cC,\,v\sim\cC'}[U(\cA,\cB)^2]
 &\ge \Var_{u\sim\cC,\,v\sim\cC'}(u_1-v_1)\\
 &=\Var_{u\sim\cC}(u_1)+\Var_{v\sim\cC'}(v_1).
 \end{aligned}
\]
Averaging over $\delta$ and $\cC,\cC'\sim\nu$ gives a lower bound
of $2c_1R^2$ by~\eqref{eq:spread}. By \Cref{lem:separation} and $|U(\cA,\cB)|\le2M$,
\[
 \begin{aligned}
 &\E_{\cC,\cC'\sim\nu}\E_{u\sim\cC,\,v\sim\cC',\,\delta\sim\plusminus K e_1}
 [\ind_{\{d_1(\cA,\cB)<2\}}U(\cA,\cB)^2]\\
 &\quad\le4M^2
 \Pp_{\substack{\cC,\cC'\sim\nu\\
 u\sim\cC,\,v\sim\cC',\,\delta\sim\plusminus K e_1}}
 \bigl(d_1(\cA,\cB)<2\bigr)
 \le4M^2\varepsilon=c_1R^2.
 \end{aligned}
\]
Thus
\[
 c_1R^2\le
 \E_{\cC,\cC'\sim\nu}\E_{u\sim\cC,\,v\sim\cC',\,\delta\sim\plusminus K e_1}
 [\ind_{\{d_1(\cA,\cB)\ge2\}}U(\cA,\cB)^2]
 \le 4M^2.
\]
By~\eqref{eq:transfer-total} with $\Phi(\cA,\cB):=U(\cA,\cB)^2$, the integral in the lemma
is of order $p_{\text{good}}^2R^2\asymp n^{-1/2}$.

Fix a good cluster $\cC$ containing $0$. By~\eqref{eq:transfer}
and~\eqref{eq:pair-center},
\begin{align*}
 &\E_p[\widehat U(\eta)\mid\cC_\eta(0)=\cC]\\
 &\quad=p_{\text{good}}\,\E_{\cC'\sim\nu}
   \E_{u\sim\cC,\,v\sim\cC',\,\delta\sim\plusminus K e_1}
   [\ind_{\{d_1(\cA,\cB)\ge2\}}U(\cA,\cB)]=0.
\end{align*}
Since $\widehat U(\eta)=0$ unless $\cC_\eta(0)$ is good, this proves the
conditional mean identity.

Conditioning on $\cC_\eta(0)=\cC$ fixes precisely the edges incident
to $\cC$. Let $G$ be the graph induced by $\Z^d\setminus\cC$.
Then $\eta_G:=\eta|_{E(G)}$ has law $\Pp_p^G$ and determines $\eta$
together with the fixed edge states.

For $a\in\cC$ and $\delta=\plusminus K e_1$, set $b:=a+\delta$ and
\[
 F_{a,\delta}(\eta_G):=
 \ind_{\mathcal E_{P(a,\delta)}}(\eta)\,U(\cC,\cC_\eta(a+\delta)).
\]
If $b\in\cC$, then $F_{a,\delta}(\eta_G)=0$.
Otherwise $\cC_\eta(b)=\cC_{\eta_G}^G(b)$, since every path from $G$
into $\cC$ meets a closed edge. In this case
\[
 \begin{aligned}
 F_{a,\delta}(\eta_G)
 &=\ind_{\{\cC_{\eta_G}^G(b)\text{ is good},\,d_1(\cC,\cC_{\eta_G}^G(b))\ge2\}}\,
   U(\cC,\cC_{\eta_G}^G(b)),\\
 |F_{a,\delta}(\eta_G)|&\le2M\ind_{\{|\cC_{\eta_G}^G(b)|\ge n\}}.
 \end{aligned}
\]
Thus $F_{a,\delta}(\eta_G)$ depends only on $\cC_{\eta_G}^G(b)$ when
$b\notin\cC$. The individual means need not vanish, but
\[
 \frac1{2|\cC|}\sum_{a\in\cC}\sum_{\delta=\plusminus K e_1}
 \E_p^G[F_{a,\delta}(\eta_G)]
 =\E_p[\widehat U(\eta)\mid\cC_\eta(0)=\cC]=0.
\]
Subtracting this average in~\eqref{eq:hat-Phi} gives
\[
 \widehat U(\eta)=\frac1{2|\cC|}\sum_{a\in\cC}\sum_{\delta=\plusminus K e_1}
       \bigl(F_{a,\delta}(\eta_G)-\E_p^G[F_{a,\delta}(\eta_G)]\bigr).
\]
For $a'\in\cC$ and $\delta'=\plusminus K e_1$, put $b':=a'+\delta'$.
All summands use the same $\eta_G\sim\Pp_p^G$, so
\[
 \begin{aligned}
 \E_p[\widehat U(\eta)^2\mid\cC_\eta(0)=\cC]
 &=\Var_p(\widehat U(\eta)\mid\cC_\eta(0)=\cC)\\
 &=\frac{1}{4|\cC|^2}\Var_p^G\!\left(
   \sum_{a\in\cC}\sum_{\delta=\plusminus K e_1}F_{a,\delta}(\eta_G)\right)\\
 &=\frac{1}{4|\cC|^2}\sum_{a,a'\in\cC}
   \sum_{\delta=\plusminus K e_1}\sum_{\delta'=\plusminus K e_1}
   \Cov_p^G(F_{a,\delta}(\eta_G),F_{a',\delta'}(\eta_G)).
 \end{aligned}
\]
The covariance vanishes if either $b$ or $b'$
lies in $\cC$. Otherwise we apply~\eqref{eq:covariance} at $b,b'$
with bound $2M$. This includes $b=b'$. Recalling
$k(x)=(1+|x|)^{6-d}$, we get
\[
 \bigl|\Cov_p^G(F_{a,\delta}(\eta_G),F_{a',\delta'}(\eta_G))\bigr|
 \lesssim (2M)^2 n^{-1/2}k(b'-b)
 \lesssim k(a'-a).
\]
For the last inequality, $M^2=(2L_0+1)^2\sqrt n$ and
$1+|a'-a|\le(1+2K)(1+|b'-b|)$. Hence
$k(b'-b)\le (1+2K)^{d-6}k(a'-a)$, with $K$ fixed in terms of $d$.
Averaging this bound over the four choices of signs gives
\[
 \E_p[\widehat U(\eta)^2\mid\cC_\eta(0)=\cC]
 \lesssim \frac{1}{|\cC|^2}\sum_{a,a'\in\cC}k(a'-a).
\]

For independent $a,a'\sim\cC$, conditional on $\cC,a$, the vertex
$a'-a$ is uniform in $\cC-a$. By~\eqref{eq:reroot} and~\eqref{eq:good-profile},
\[
 \begin{aligned}
 \E_{\cC\sim\nu}\!\left[\frac1{|\cC|^2}
       \sum_{a,a'\in\cC}k(a'-a)\right]
 &=\E_{\cC\sim\nu}\E_{a\sim\cC}
       \left[\frac1{|\cC-a|}\sum_{x\in\cC-a}k(x)\right]\\
 &=\E_{\cC\sim\nu}\!\left[\frac1{|\cC|}\sum_{x\in\cC}k(x)\right]\\
 &\le\frac1n\sum_{x\in\Z^d}k(x)\Pp_{\cC\sim\nu}(x\in\cC)\\
 &\le\frac{C_1}{n}\sum_{x\in\Z^d}k(x)H(x)\lesssim\frac1n.
 \end{aligned}
\]
Here $|\cC|\ge n$ and $\sum_x k(x)H(x)<\infty$ by~\eqref{eq:diagrams}.
Restoring the probability that $\cC_\eta(0)$ is good gives
\[
 \|\widehat U\|_{L^2(\pi_p)}^2
 =p_{\text{good}}\,\E_{\cC\sim\nu}
   \bigl[\E_p[\widehat U(\eta)^2\mid\cC_\eta(0)=\cC]\bigr]
 \lesssim\frac{p_{\text{good}}}{n}\asymp n^{-3/2}.
\]
\end{proof}

We now bound $\mathsf B(f)$ by opening the corridor and summing
increments of the corrected coordinate along an open path.

\begin{proposition}[Cost of joining two good clusters]\label{prop:comparison}
Under $\mathcal V$, write $P:=P(a,\delta)$ and $\omega:=\Psi_P\eta$.
For every $f\in\operatorname{Dom}(I_p)$,
\[
 \begin{aligned}
 \int [f(\Psi_{P(a,\delta)}\eta)-f(\eta)]^2\,\dd\mathcal V(\eta,a,\delta,y)&\lesssim n^{-1}I_p(f),\\
 \int D_f(\Psi_{P(a,\delta)}\eta,y)^2\,\dd\mathcal V(\eta,a,\delta,y)&\lesssim nJ_p(f).
 \end{aligned}
\]
Consequently,
\begin{equation}\label{eq:comparison}
 \mathsf B(f)\lesssim n^{-1}I_p(f)+nJ_p(f).
\end{equation}
\end{proposition}

\begin{proof}
Fix a measurable representative of $f$. By~\eqref{eq:Bn},
\[
 D_f(\eta,y)=D_f(\omega,y)+[f(\omega)-f(\eta)]
             -[f(\theta_y\omega)-f(\theta_y\eta)].
\]
Under $\theta_y$, each edge $e$ becomes $e-y$. Reversing the translated
corridor gives $P(b-y,-\delta)$ with $b=a+\delta$, so
$\theta_y\omega=\Psi_{P(b-y,-\delta)}(\theta_y\eta)$.
By reversal invariance the two bracketed terms have equal integrated
squares. Cauchy--Schwarz gives
\[
 \begin{aligned}
 \mathsf B(f)
 &\le 6\int [f(\Psi_{P(a,\delta)}\eta)-f(\eta)]^2\,\dd\mathcal V(\eta,a,\delta,y)\\
 &\quad+3\int D_f(\Psi_{P(a,\delta)}\eta,y)^2\,\dd\mathcal V(\eta,a,\delta,y).
 \end{aligned}
\]

For each fixed corridor $P$, all changes occur in the deterministic set
\[
 S(P):=\{e\in\Ed:e\text{ has an endpoint in }P\},
 \qquad |S(P)|\le 2d(K+1).
\]
Obtain $\eta'$ from $\eta\sim\Pp_p$ by independently resampling each edge
in $S(P)$ from $\operatorname{Ber}(p)$. Here $\Pp$ and $\E$ refer to this coupling. Since
$\pc/2\le p\le\pc$ and $\Psi_P\eta$ is fixed given $\eta$,
\[
 c_{\rm loc}:=\min\{\pc/2,1-\pc\}^{2d(K+1)}>0,\qquad
 \Pp(\eta'=\Psi_P\eta\mid\eta)\ge c_{\rm loc}.
\]
Thus for every nonnegative measurable $F(\eta,\eta')$,
\[
 c_{\rm loc}\E_p[F(\eta,\Psi_P\eta)]
 \le \E[\ind_{\{\eta'=\Psi_P\eta\}}F(\eta,\eta')]
 \le \E[F(\eta,\eta')].
\]
In particular, since $\eta'\sim\Pp_p$, every nonnegative measurable
function $F$ of a single configuration satisfies
\[
 \E_p[F(\Psi_P\eta)]\le c_{\rm loc}^{-1}\E_p[F(\eta)].
\]
Since corridors and translations are countable, the integrals are
independent of the representative of $f$.

For fixed $\eta,P$, the change at $0$ does not depend on $y$.
Summing over $y\in\cC_\eta(b)$ in~\eqref{eq:Vn} leaves weight
$1/(2|\cC_\eta(0)|)\le 1/(2n)$ on each retained corridor. Thus
\[
 \begin{aligned}
 &\int [f(\Psi_{P(a,\delta)}\eta)-f(\eta)]^2\,\dd\mathcal V(\eta,a,\delta,y)\\
 &\quad=\E_p\!\left[\sum_P
 \frac{\ind_{\{a\in\cC_\eta(0)\}}\ind_{\mathcal E_P}(\eta)}{2|\cC_\eta(0)|}
 [f(\Psi_P\eta)-f(\eta)]^2\right]\\
 &\quad\le\frac1{2n}\sum_P\E_p[(f(\Psi_P\eta)-f(\eta))^2].
 \end{aligned}
\]
Given the edges outside $S(P)$, $f(\eta)$ and $f(\eta')$ are
independent and identically distributed. The resampling bound and
\eqref{eq:poincare} on $S(P)$ give
\[
 \begin{aligned}
 c_{\rm loc}\E_p[(f(\Psi_P\eta)-f(\eta))^2]
 &\le \E[(f(\eta')-f(\eta))^2]\\
 &=2\E_p\!\left[\Var_p
   \bigl(f(\eta)\mid(\eta(e))_{e\notin S(P)}\bigr)\right]\\
 &\le 2p(1-p)\sum_{e\in S(P)}\E_p[(\partial_e f(\eta))^2].
 \end{aligned}
\]
For each sign of $\delta$, a given vertex can occupy any of the
$K+1$ positions along $P$. Counting both endpoints of an edge $e$
gives at most $4(K+1)$ corridors with $e\in S(P)$. Interchanging
the sums over $P$ and $e$ now yields
\[
 \begin{aligned}
 &\int [f(\Psi_{P(a,\delta)}\eta)-f(\eta)]^2\,\dd\mathcal V(\eta,a,\delta,y)\\
 &\quad\le \frac{p(1-p)}{c_{\rm loc}n}\sum_{e\in\Ed}
 \E_p[(\partial_e f(\eta))^2]\sum_P\ind_{\{e\in S(P)\}}\\
 &\quad\le \frac{4(K+1)}{c_{\rm loc}n}I_p(f).
 \end{aligned}
\]

For the displacement we retain $y$. With both clusters taken in
$\eta$,~\eqref{eq:Vn} gives
\[
 \begin{aligned}
 &\int D_f(\Psi_{P(a,\delta)}\eta,y)^2\,\dd\mathcal V(\eta,a,\delta,y)\\
 &\quad=\E_p\!\left[\sum_P\sum_{y\in\Z^d}
 \frac{\ind_{\{a\in\cC_\eta(0)\}}\ind_{\mathcal E_P}(\eta)\ind_{\{y\in\cC_\eta(b)\}}}
      {2|\cC_\eta(0)|\,|\cC_\eta(b)|}
 D_f(\Psi_P\eta,y)^2\right].
 \end{aligned}
\]
Each nonzero weight is at most $1/(2n^2)$. Write
$\cC:=\cC_\omega(0)$ and $\ell:=2B_0\sqrt n+K$. By \Cref{def:corridor}
and the bounds following it, every retained sample satisfies
\[
 2n\le|\cC|\le(2A_0+1)n,\qquad y\in\cC,\qquad \dist_\cC(0,y)\le \ell.
\]
For any $\omega$ and $y\in\cC_\omega(0)$, let $\gamma(\omega,y)$
be the lexicographically first shortest open path from $0$ to $y$.
Write $E(\gamma(\omega,y))$ for its set of undirected edges. On a retained sample,
$0$ and $y$ were disconnected in $\eta$, so $\gamma(\omega,y)$ must use an
edge opened by $\Psi_P$. Thus $E(P)\cap E(\gamma(\omega,y))\ne\varnothing$.

For fixed $P$, set
\[
 F_P(\omega):=
 \sum_{\substack{y\in\cC\\\dist_{\cC}(0,y)\le \ell}}
 \ind_{\{E(P)\cap E(\gamma(\omega,y))\ne\varnothing\}}D_f(\omega,y)^2
 \qquad\text{if }2n\le|\cC|\le(2A_0+1)n,
\]
and $F_P(\omega):=0$ otherwise. Each retained $y$ occurs in this sum,
so the weight bound and resampling comparison give
\[
 \begin{aligned}
 \int D_f(\Psi_{P(a,\delta)}\eta,y)^2\,\dd\mathcal V(\eta,a,\delta,y)
 &\le\frac1{2n^2}\sum_P\E_p[F_P(\Psi_P\eta)]\\
 &\le\frac1{2c_{\rm loc}n^2}\E_p\!\left[\sum_P F_P(\eta)\right].
 \end{aligned}
\]
For the rest of the proof, write $\cC:=\cC_\eta(0)$ for $\eta\sim\Pp_p$.
Each edge parallel to $e_1$ lies in $K$ corridors of each orientation.
No other edge occurs in $E(P)$. For fixed
$(\eta,y)$ with $|E(\gamma(\eta,y))|\le \ell$,
\[
 \sum_P\ind_{\{E(P)\cap E(\gamma(\eta,y))\ne\varnothing\}}
 \le\sum_{e\in E(\gamma(\eta,y))}\sum_P\ind_{\{e\in E(P)\}}
 \le 2K|E(\gamma(\eta,y))|\le 2K\ell.
\]

A second factor of $\ell$ comes from Cauchy--Schwarz along $\gamma(\eta,y)$. Set
\[
 q_f(\eta):=\sum_{\|z\|_1=1}\eta(\{0,z\})D_f(\eta,z)^2,
 \qquad \E_p[q_f(\eta)]=2dJ_p(f)
\]
by~\eqref{eq:intro-J}. At a vertex $u$ the corresponding sum is
$q_f(\theta_u\eta)$. Write $m:=|E(\gamma(\eta,y))|\le \ell$ and list the
vertices of $\gamma(\eta,y)$ in order as $v_0=0,\ldots,v_m=y$. Telescoping the corrected coordinate
$x_1+f(\theta_x\eta)$ along the path and applying Cauchy--Schwarz gives
\[
 \begin{aligned}
 D_f(\eta,y)^2
 &=\left(\sum_{i=0}^{m-1}
 D_f(\theta_{v_i}\eta,v_{i+1}-v_i)\right)^2\\
 &\le m\sum_{i=0}^{m-1}D_f(\theta_{v_i}\eta,v_{i+1}-v_i)^2
 \le \ell\sum_{u\in\cC}q_f(\theta_u\eta).
 \end{aligned}
\]
The path is open and simple, and the sum over $u$ counts each edge of $\cC$
once from each endpoint.

There are at most $|\cC|$ choices of $y$. The sum over $u$ gives
another factor $|\cC|$ when written as a uniform average. Thus,
on the size event in $F_P(\eta)$,
\[
 \begin{aligned}
 \frac1{2n^2}\sum_P F_P(\eta)
 &\le \frac{2K\ell}{2n^2}\,|\cC|\,\ell\sum_{u\in\cC}q_f(\theta_u\eta)\\
 &=K \ell^2\left(\frac{|\cC|}{n}\right)^2
 \E_{u\sim\cC}[q_f(\theta_u\eta)]
 \lesssim \ell^2\E_{u\sim\cC}[q_f(\theta_u\eta)].
 \end{aligned}
\]
Outside this size range the left side vanishes. By~\eqref{eq:cluster-average}
with $g(\eta,u):=q_f(\theta_u\eta)$,
\[
 \begin{aligned}
 \int D_f(\Psi_{P(a,\delta)}\eta,y)^2\,\dd\mathcal V(\eta,a,\delta,y)
 &\lesssim \ell^2\E_p\!\left[
     \E_{u\sim\cC_\eta(0)}[q_f(\theta_u\eta)]\right]\\
 &=\ell^2\E_p[q_f(\eta)]=2d\ell^2J_p(f)\lesssim nJ_p(f),
 \end{aligned}
\]
since $\ell=2B_0\sqrt n+K$ and $K$ is fixed. Combining the two
estimates proves~\eqref{eq:comparison}.
\end{proof}

\begin{proof}[Proof of \Cref{lem:lower-bound}\ref{item:lower-window}]
For $g\in L^2(\pi_p)$, reversal invariance, translation invariance of
$U$ and its antisymmetry give
\[
 \begin{aligned}
 &\int U(\cC_\eta(0),\cC_\eta(a+\delta))\,g(\theta_y\eta)\,
       \dd\mathcal V(\eta,a,\delta,y)\\
 &\quad=\int U(\cC_\eta(a+\delta)-y,\cC_\eta(0)-y)\,g(\eta)\,
       \dd\mathcal V(\eta,a,\delta,y)\\
 &\quad=-\int U(\cC_\eta(0),\cC_\eta(a+\delta))\,g(\eta)\,
       \dd\mathcal V(\eta,a,\delta,y).
 \end{aligned}
\]
Subtracting the term at $0$ and using~\eqref{eq:hat-Phi} yields
\begin{equation}\label{eq:pair-reversal}
 \begin{aligned}
 &\int U(\cC_\eta(0),\cC_\eta(a+\delta))\,[g(\theta_y\eta)-g(\eta)]\,
       \dd\mathcal V(\eta,a,\delta,y)\\
 &\quad=-2\int U(\cC_\eta(0),\cC_\eta(a+\delta))\,g(\eta)\,
       \dd\mathcal V(\eta,a,\delta,y)\\
 &\quad=-2\E_p[\widehat U(\eta)g(\eta)]
       =-2\langle\widehat U,g\rangle_{L^2(\pi_p)}.
 \end{aligned}
\end{equation}

To express the barycenter displacement as a corrected coordinate, set
\[
 \chi(\eta):=
 \begin{cases}
 \bar x_1(\cC_\eta(0)),&\cC_\eta(0)\text{ is good},\\
 0,&\text{otherwise}.
 \end{cases}
\]
If $\cC_\eta(x)$ is good, then
\[
 x_1+\chi(\theta_x\eta)
 =x_1+\bar x_1(\cC_\eta(x)-x)=\bar x_1(\cC_\eta(x)).
\]
On the support of $\mathcal V$, both clusters are good and
$\cC_\eta(y)=\cC_\eta(a+\delta)$, so
\[
 D_\chi(\eta,y)=\Delta(\cC_\eta(0),\cC_\eta(a+\delta)).
\]
Moreover, $|\chi(\eta)|\le L_0R$ and $\chi(\eta)$ depends only on $\cC_\eta(0)$.
By \Cref{lem:pair},
\[
 \langle\widehat U,\chi\rangle_{L^2(\pi_p)}
 =\E_p\!\left[\chi(\eta)\,\E_p[\widehat U(\eta)\mid\cC_\eta(0)]\right]=0.
\]
Hence~\eqref{eq:pair-reversal} with $g(\eta):=\chi(\eta)$ gives
\[
 \begin{aligned}
 &\int U(\cC_\eta(0),\cC_\eta(a+\delta))\,y_1\,
       \dd\mathcal V(\eta,a,\delta,y)\\
 &\quad=\int U(\cC_\eta(0),\cC_\eta(a+\delta))\,D_\chi(\eta,y)\,
       \dd\mathcal V(\eta,a,\delta,y)\\
 &\quad=\int U(\cC_\eta(0),\cC_\eta(a+\delta))\,
       \Delta(\cC_\eta(0),\cC_\eta(a+\delta))\,\dd\mathcal V(\eta,a,\delta,y).
 \end{aligned}
\]

Since $\kappa(\cA,\cB)=\kappa(\cC,\cC')$ is constant in the inner
average, \eqref{eq:transfer-total} and~\eqref{eq:pair-center} give
\[
 \begin{aligned}
 &\int U(\cC_\eta(0),\cC_\eta(a+\delta))\,
       \kappa(\cC_\eta(0),\cC_\eta(a+\delta))\,\dd\mathcal V(\eta,a,\delta,y)\\
 &\quad=p_{\text{good}}^2\,\E_{\cC,\cC'\sim\nu}\!\left[
 \kappa(\cC,\cC')\,
 \E_{u\sim\cC,\,v\sim\cC',\,\delta\sim\plusminus K e_1}
 \bigl[\ind_{\{d_1(\cA,\cB)\ge2\}}U(\cA,\cB)\bigr]\right]=0.
 \end{aligned}
\]
Subtracting this identity from the preceding one and using
\Cref{def:centering} gives
\[
 \begin{aligned}
 &\int U(\cC_\eta(0),\cC_\eta(a+\delta))\,y_1\,
       \dd\mathcal V(\eta,a,\delta,y)\\
 &\quad=\int U(\cC_\eta(0),\cC_\eta(a+\delta))^2\,
       \dd\mathcal V(\eta,a,\delta,y).
 \end{aligned}
\]

Now let $f\in\operatorname{Dom}(I_p)$, since~\eqref{eq:scale} is
immediate if $I_p(f)=\infty$. Applying~\eqref{eq:pair-reversal}
with $g(\eta):=f(\eta)$ and using $\E_p[\widehat U(\eta)]=0$ from \Cref{lem:pair},
we obtain
\[
 \begin{aligned}
 &\int U(\cC_\eta(0),\cC_\eta(a+\delta))^2\,
       \dd\mathcal V(\eta,a,\delta,y)\\
 &\quad=\int U(\cC_\eta(0),\cC_\eta(a+\delta))\,D_f(\eta,y)\,
       \dd\mathcal V(\eta,a,\delta,y)\\
 &\qquad-\int U(\cC_\eta(0),\cC_\eta(a+\delta))\,[f(\theta_y\eta)-f(\eta)]\,
       \dd\mathcal V(\eta,a,\delta,y)\\
 &\quad=\int U(\cC_\eta(0),\cC_\eta(a+\delta))\,D_f(\eta,y)\,
       \dd\mathcal V(\eta,a,\delta,y)
       +2\langle\widehat U,f-\E_p[f(\eta)]\rangle_{L^2(\pi_p)}.
 \end{aligned}
\]
Cauchy--Schwarz, \eqref{eq:Bn} and \Cref{lem:pair} give
\[
 \begin{aligned}
 &\left|\int U(\cC_\eta(0),\cC_\eta(a+\delta))\,D_f(\eta,y)\,
       \dd\mathcal V(\eta,a,\delta,y)\right|\\
 &\quad\le\left(\int U(\cC_\eta(0),\cC_\eta(a+\delta))^2\,
       \dd\mathcal V(\eta,a,\delta,y)\right)^{1/2}\sqrt{\mathsf B(f)}
 \lesssim n^{-1/4}\sqrt{\mathsf B(f)},\\
 &\bigl|\langle\widehat U,f-\E_p[f(\eta)]\rangle_{L^2(\pi_p)}\bigr|
 \le\|\widehat U\|_{L^2(\pi_p)}\sqrt{\Var_p(f(\eta))}
 \lesssim n^{-3/4}\sqrt{\Var_p(f(\eta))}.
 \end{aligned}
\]
By the lower bound in \Cref{lem:pair},
\[
 n^{-1/2}\lesssim n^{-1/4}\sqrt{\mathsf B(f)}
                    +n^{-3/4}\sqrt{\Var_p(f(\eta))}.
\]
Multiplying by $n^{3/4}$ and squaring, we conclude from
\eqref{eq:comparison} and~\eqref{eq:poincare} that
\[
 \sqrt n\lesssim n\mathsf B(f)+\Var_p(f(\eta))
 \lesssim I_p(f)+n^2J_p(f).
\]
\end{proof}

\subsection{The supercritical lower bound}\label{sec:supercritical-lower}

We test the cube estimate of Gu, Hutchcroft, and Li~\cite[(10.10)]{GHL}
with the corrected coordinate, removing the correction on the two
prescribed faces.

\begin{proof}[Proof of \Cref{lem:lower-bound}\ref{item:lower-super}]
At $p=1$ the claim follows from $J_1(f)=1/d$. Fix $\pc<p<1$ and
$f\in L^2(\pi_p)$. For odd $L\ge3$, put $m:=(L-1)/2$.
The prescribed faces in \Cref{sec:boxes} lie at $x_1=-m$ and
$x_1=m+1$. Set
\[
 u(x,\eta):=
 \begin{cases}
 x_1,&x\in[\partial\Lambda_L]^\pm,\\
 x_1+f(\theta_x\eta),&x\in\Lambda_L^+\setminus[\partial\Lambda_L]^\pm.
 \end{cases}
\]
Since~\eqref{eq:box-minimum} is pointwise in $\eta$, $u(\cdot,\eta)$ is
admissible even if $f(\theta_x\eta)$ depends on edges outside the box.

Write $\nabla_j u(x,\eta):=u(x+e_j,\eta)-u(x,\eta)$ for $x\in\Lambda_L$ and $1\le j\le d$. If both
endpoints are free, then
\[
 \nabla_j u(x,\eta)=\ind_{\{j=1\}}+f(\theta_{x+e_j}\eta)-f(\theta_x\eta).
\]
Extending the sum of these nonnegative terms to all of $E_d^+(\Lambda_L)$,
we count each edge once. Translation invariance and the second
expression in~\eqref{eq:intro-J} give
\[
 \begin{aligned}
 &\frac1{L^d}\sum_{x\in\Lambda_L}\E_p\sum_{j=1}^d
 \eta(\{x,x+e_j\})
 \bigl[\ind_{\{j=1\}}+f(\theta_{x+e_j}\eta)-f(\theta_x\eta)\bigr]^2\\
 &\quad=\E_p\sum_{j=1}^d\eta(\{0,e_j\})
 \bigl[\ind_{\{j=1\}}+f(\theta_{e_j}\eta)-f(\eta)\bigr]^2
 =dJ_p(f).
 \end{aligned}
\]

Transverse edges meeting a prescribed face lie entirely in that face
and contribute zero. The edges $\{x,x+e_1\}$ meeting the left and right
faces start at $x_1=-m$ and $x_1=m$, respectively, with increments
\[
 \nabla_1 u(x,\eta)=
 \begin{cases}
 1+f(\theta_{x+e_1}\eta),&x_1=-m,\\
 1-f(\theta_x\eta),&x_1=m.
 \end{cases}
\]
There are $L^{d-1}$ such edges in each layer. The open-edge
indicator may depend on the correction, so we bound it by one.
Using $(1\pm t)^2\le2(1+t^2)$ and translation invariance, we obtain
\[
 \begin{aligned}
 &\frac1{L^d}\sum_{\substack{x\in\Lambda_L\\ |x_1|=m}}
 \E_p\!\left[\eta(\{x,x+e_1\})[\nabla_1 u(x,\eta)]^2\right]\\
 &\quad\le\frac{2L^{d-1}}{L^d}\,2\bigl(1+\|f\|_{L^2(\pi_p)}^2\bigr)
 =\frac4L\bigl(1+\|f\|_{L^2(\pi_p)}^2\bigr).
 \end{aligned}
\]
For all sufficiently large odd $L$, \Cref{prop:box-energy}\ref{item:cube}
and~\eqref{eq:box-minimum} now give
\begin{equation}\label{eq:box-test}
 \begin{aligned}
 (p-\pc)^3
 &\lesssim a(\Lambda_L,p)\\
 &\le\frac1{L^d}\E_p\sum_{x\in\Lambda_L}\sum_{j=1}^d
 \eta(\{x,x+e_j\})[\nabla_j u(x,\eta)]^2\\
 &\le dJ_p(f)+\frac4L\bigl(1+\|f\|_{L^2(\pi_p)}^2\bigr).
 \end{aligned}
\end{equation}
With $p$ and $f$ fixed, the boundary term tends to zero as $L$
tends to infinity through odd integers. This gives
$J_p(f)\gtrsim(p-\pc)^3$, as claimed.
\end{proof}

\section{Proof of \texorpdfstring{\Cref{lem:upper-bound}}{Lemma 1.7} (upper bounds)}\label{sec:upper}

Throughout this section $d\ge11$. Below $\pc$ we make the corrected
coordinate constant on each cluster. In the critical window we
average a harmonic function over translates of a finite box and
apply the smoothing operator of \Cref{def:smoothing}.

For \Cref{lem:upper-bound}\ref{item:upper-window} we need a single
function with small $J_p$ and controlled $I_p$. For $R$ and $p$ as in
that lemma, put $q:=\pc+a_0R^{-2}$, so that $q-p\asymp R^{-2}$, and
let $f:=T_{p,q}v_R$, where $v_R$ is the translation average of
harmonic potentials defined in~\eqref{eq:box-average}.
By~\eqref{eq:transportJ}, $J_p(f)\le(p/q)J_q(v_R)$, and
\Cref{lem:box-average} gives $J_q(v_R)\lesssim R^{-6}$. The difficulty
is to control the effect of refreshing one edge on the minimizing
potential in the box. Using~\eqref{eq:smoothing} directly gives
$I_p(f)\lesssim R^2\Var_q(v_R(\eta))$, and the direct second moment
estimate in \Cref{sec:trial-I} gives only
$\Var_q(v_R(\eta))\lesssim1+\log R$. To avoid this logarithmic loss,
we compare $v_R$ with a truncated barycenter $g_R$ in~\eqref{eq:split-I}:
\Cref{lem:merge} and~\eqref{eq:trial-remainder} give
$I_q(g_R)\lesssim R^2$ and $\|v_R-g_R\|_{L^2(\pi_q)}^2\lesssim1$, hence
$I_p(f)\lesssim R^2$ without estimating $I_q(v_R)$.

\subsection{Construction of the test functions}\label{sec:trial-construction}

For \Cref{lem:upper-bound}\ref{item:upper-sub}, write $\cC_\eta(0)$
for the origin cluster in $\Z^d$ and use the barycenter~\eqref{eq:barycentre} to set
\[
 g(\eta):=
 \begin{cases}
 \bar x_1(\cC_\eta(0)),&|\cC_\eta(0)|<\infty,\\
 0,&|\cC_\eta(0)|=\infty.
 \end{cases}
\]

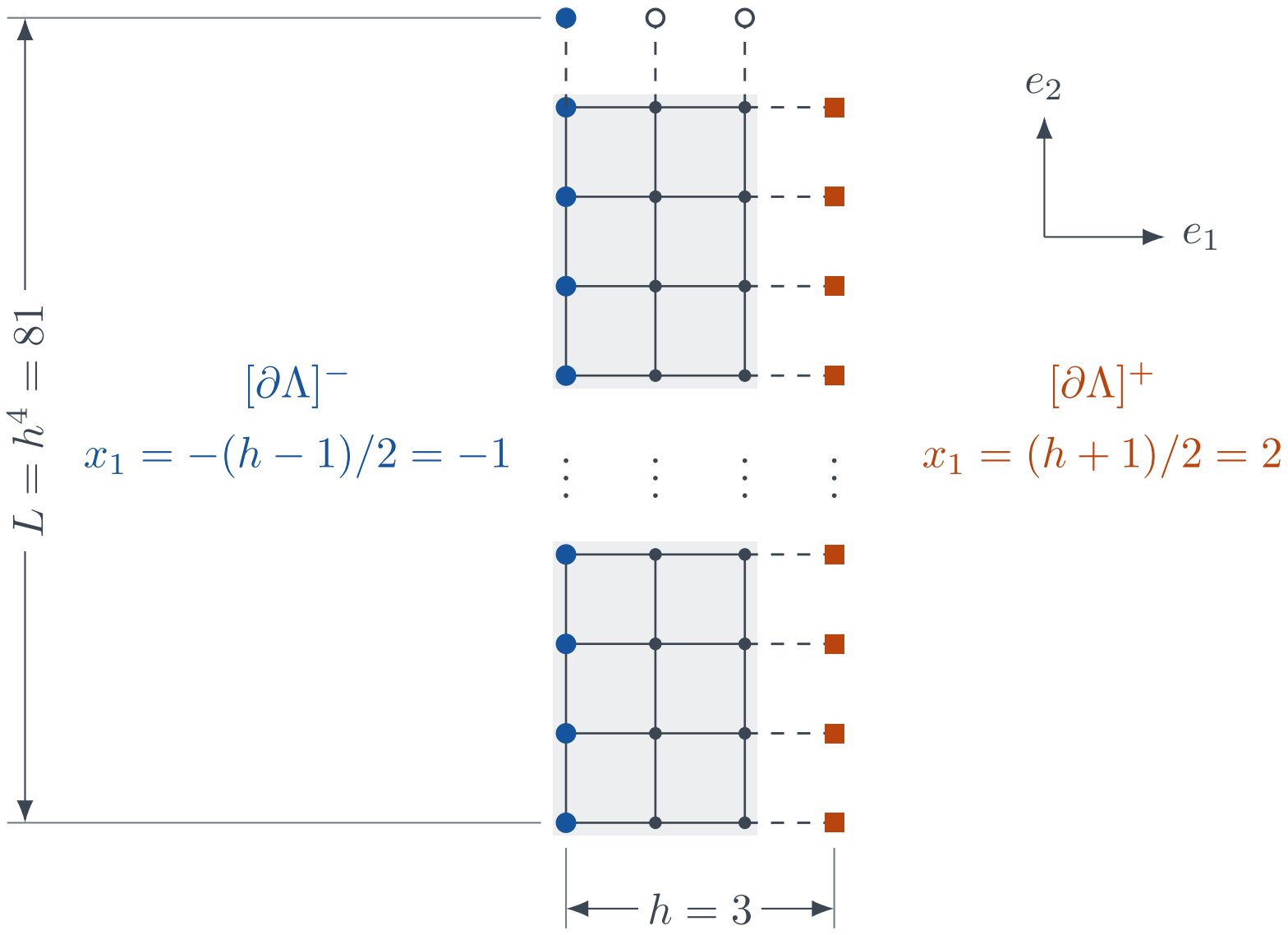
\begin{figure}[htbp]
\centering
\begin{tikzpicture}[x=.72cm,y=.72cm,every node/.style={font=\small}]
 \definecolor{minusface}{RGB}{22,84,157}
 \definecolor{plusface}{RGB}{185,68,13}
 \definecolor{gridink}{RGB}{60,70,82}
 \foreach \bottom/\top in {0/3,5/8}{
  \fill[gridink!9] (-.14,{\bottom-.14}) rectangle (2.14,{\top+.14});
  \foreach \x in {0,1,2}
   \draw[gridink,line width=.5pt] (\x,\bottom)--(\x,\top);
 }
 \foreach \y in {0,1,2,3,5,6,7,8}{
  \draw[gridink,line width=.5pt] (0,\y)--(2,\y);
  \draw[gridink,dashed,line width=.55pt] (2,\y)--(3,\y);
  \foreach \x in {1,2}
   \fill[gridink] (\x,\y) circle (1.45pt);
  \fill[minusface] (0,\y) circle (2.35pt);
  \fill[plusface] (3,\y) ++(-2.2pt,-2.2pt) rectangle ++(4.4pt,4.4pt);
 }
 \foreach \x in {0,1,2}
  \draw[gridink,dashed,line width=.55pt] (\x,8)--(\x,9);
 \fill[minusface] (0,9) circle (2.35pt);
 \foreach \x in {1,2}
  \draw[gridink,fill=white,line width=.7pt] (\x,9) circle (1.95pt);
 \foreach \x in {0,1,2,3}
  \node[gridink] at (\x,4) {$\vdots$};
 \node[minusface,align=center] at (-3.0,4.5)
   {$[\partial\Lambda]^-$\\[4pt]$x_1=-(h-1)/2=-1$};
 \node[plusface,align=center] at (6,4.5)
   {$[\partial\Lambda]^+$\\[4pt]$x_1=(h+1)/2=2$};
 \draw[gridink!70,thin] (-.28,0)--(-6.25,0) (-.28,9)--(-6.25,9)
   (0,-.28)--(0,-1.18) (3,-.28)--(3,-1.18);
 \draw[{Latex[length=1.8mm]}-{Latex[length=1.8mm]},gridink]
   (-6.05,0)--node[fill=white,inner sep=3pt,rotate=90] {$L=h^4=81$} (-6.05,9);
 \draw[{Latex[length=1.8mm]}-{Latex[length=1.8mm]},gridink]
   (0,-.96)--node[fill=white,inner sep=2pt] {$h=3$} (3,-.96);
 \draw[-{Latex[length=1.8mm]},gridink] (5.35,6.55)--(6.7,6.55) node[right] {$e_1$};
 \draw[-{Latex[length=1.8mm]},gridink] (5.35,6.55)--(5.35,7.9) node[above] {$e_2$};
\end{tikzpicture}
\caption{The choice $L=h^4$ for $d=2$ and $h=3$, with the same
orientation and boundary conditions as in Figure~\ref{fig:forward-box}.
The shaded box has $3$ columns and $81$ rows, with intermediate rows
omitted. The prescribed faces are $3$ horizontal steps apart.
The added vertex at the upper left belongs to $[\partial\Lambda]^-$.
The two hollow circles to its right are free.}
\label{fig:rectangular-box}
\end{figure}

For part~\ref{item:upper-window}, take $a_0\in(0,1]$ from
\Cref{prop:box-energy}\ref{item:rectangle}. For a sufficiently large
integer $R$ and $|p-\pc|\le a_0/(2R^2)$, set
\[
 q:=\pc+a_0R^{-2},\qquad
 0<p<q<1,\qquad \frac{a_0}{2R^2}\le q-p\le\frac{3a_0}{2R^2}.
\]
With the notation of \Cref{sec:boxes}, put
\[
 h:=2\lfloor(R-1)/2\rfloor+1,\qquad L:=h^4,\qquad
 \Lambda:=\Lambda_{h,L}.
\]
Both $h$ and $L$ are odd, with $R-1\le h\le R$. Thus
$q-\pc\le a_0h^{-2}$ and
\[
 a(\Lambda,q)\lesssim h^{-6}
\]
by \Cref{prop:box-energy}\ref{item:rectangle}. In~\eqref{eq:box-minimum},
the prescribed values are $-(h-1)/2$ on $[\partial\Lambda]^-$ and
$(h+1)/2$ on $[\partial\Lambda]^+$ (Figure~\ref{fig:rectangular-box}).

For $x\in\Lambda^+$, set
\[
 \cC_\eta^\Lambda(x):=\text{the component of }x
 \text{ in }\bigl(\Lambda^+,\{e\in E_d^+(\Lambda):\eta(e)=1\}\bigr).
\]
We minimize the energy separately on each component $\cC$. If
$\cC$ meets $[\partial\Lambda]^\pm$, run a simple random walk on
$\cC$ from $x\in\cC$. Let $Y$ be the first vertex it visits in
$[\partial\Lambda]^\pm$, with $Y=x$ if $x$ is on either face.
Set $u_\Lambda(x,\eta):=\E_x^{\cC}[Y_1]$, where $\E_x^{\cC}$ averages
only over this walk with $\eta$ fixed.
By Levin, Peres, and Wilmer~\cite[Proposition~9.1]{LPW}, this is the
unique solution of
\begin{equation}\label{eq:box-harmonic}
 \begin{cases}
 \displaystyle\sum_{y:\{x,y\}\in E(\cC)}
 [u_\Lambda(y,\eta)-u_\Lambda(x,\eta)]=0,
     &x\in\cC\setminus[\partial\Lambda]^\pm,\\
 u_\Lambda(x,\eta)=x_1,&x\in\cC\cap[\partial\Lambda]^\pm.
 \end{cases}
\end{equation}
On a component meeting neither face, take the constant
$u_\Lambda(x,\eta):=\bar x_1(\cC)$. Thus $u_\Lambda(\cdot,\eta)$ attains the
minimum in~\eqref{eq:box-minimum} and in both cases
\[
 \min_{y\in\cC}y_1\le u_\Lambda(x,\eta)\le\max_{y\in\cC}y_1
 \qquad(x\in\cC).
\]

For $x\in\Lambda$ and $1\le i\le d$,
$(\theta_{-x}\eta)(\{x,x+e_i\})=\eta(\{0,e_i\})$.
We therefore use $\theta_{-x}\eta$ to place the origin at $x$ and set
\begin{equation}\label{eq:box-average}
 \begin{aligned}
 v_\Lambda(x,\eta)&:=u_\Lambda(x,\eta)-x_1\qquad(x\in\Lambda^+),\\
 v_R(\eta)&:=\E_{x\sim\Lambda}[v_\Lambda(x,\theta_{-x}\eta)]
 =\frac1{|\Lambda|}\sum_{x\in\Lambda}
     [u_\Lambda(x,\theta_{-x}\eta)-x_1].
 \end{aligned}
\end{equation}
We have $|v_\Lambda(x,\eta)|\le h$, $|v_R(\eta)|\le h$ and
$v_\Lambda(x,\eta)=0$ for $x\in[\partial\Lambda]^\pm$.
For independent $\eta\sim\Pp_p$ and $\xi\sim\Pp_{(q-p)/(1-p)}$, set
\begin{equation}\label{eq:trial-function}
 f(\eta):=(T_{p,q}v_R)(\eta)=\E[v_R(\eta\vee\xi)\mid\eta].
\end{equation}
Since $v_R\in L^2(\pi_q)$, \Cref{lem:smoothing} gives
$f\in\operatorname{Dom}(I_p)$.

\subsection{Bounds for \texorpdfstring{$I_p$}{I\_p}}\label{sec:trial-I}

For $t\in\R$ and $k\in\mathbb N$, set
\[
 b_R(t):=(-R)\vee(t\wedge R),\qquad
 \psi_R(k):=1\wedge\bigl((2-k/R^4)\vee0\bigr).
\]
For finite $\cC_\eta(0)$ define
\[
 g_R(\eta):=\psi_R(|\cC_\eta(0)|)\,\E_{y\sim\cC_\eta(0)}[b_R(y_1)],
\]
and set $g_R(\eta):=0$ otherwise. Since $q-p\asymp R^{-2}$,
\eqref{eq:split-I} reduces the estimate on $I_p(f)$ to
\[
 I_q(g_R)\lesssim R^2,\qquad
 \|v_R-g_R\|_{L^2(\pi_q)}^2\lesssim1.
\]

\begin{lemma}\label{lem:merge}
We have $I_q(g_R)\lesssim R^2$. For $\pc/2\le s<\pc$,
$g\in L^2(\pi_s)$ and $I_s(g)\lesssim(\pc-s)^{-1}$.
\end{lemma}
\begin{proof}
We have $|g_R(\eta)|\le R$ and $|g(\eta)|\le\diam_{\rm ext}\cC_\eta(0)$,
so~\eqref{eq:submoments} gives $g\in L^2(\pi_s)$ for $\pc/2\le s<\pc$.
To estimate $I_q(g_R)$ and $I_s(g)$ together, write both as $I_s(g_r)$ with
\[
 r:=
 \begin{cases}
 R,&s=q,\\
 \infty,&\pc/2\le s<\pc,
 \end{cases}
 \qquad
 g_\infty(\eta):=g(\eta),\quad b_\infty(t):=t,\quad \psi_\infty(k):=1.
\]
Write $D_r(\cC):=\diam_{\rm ext}\cC\wedge r$ for any cluster.
For finite $\cC$ and $x\in\Z^d$, set
$\beta_x(\cC):=\E_{y\sim\cC}[b_r(y_1-x_1)]$. Since
$\cC_{\theta_x\eta}(0)=\cC_\eta(x)-x$, we have
\[
 g_r(\theta_x\eta)=\psi_r(|\cC|)\beta_x(\cC)
 \qquad\text{if }\cC_\eta(x)=\cC,\quad |\cC|<\infty.
\]

Since $\theta_x(\eta^{e,b})=(\theta_x\eta)^{e-x,b}$ for $b\in\{0,1\}$,
\[
 \partial_e(g_r\circ\theta_x)(\eta)
 =(\partial_{e-x}g_r)(\theta_x\eta).
\]
Each undirected edge in $\Ed$ occurs once as $\{0,e_j\}-x$. In the $j$th
summand put $e:=\{0,e_j\}$. Since $\partial_e(g_r\circ\theta_x)(\eta)$
does not depend on $\eta(e)$, translation invariance and Tonelli give
\[
 \begin{aligned}
 I_s(g_r)
 &=s(1-s)\sum_{j=1}^d\sum_{x\in\Z^d}
      \E_s\!\left[(\partial_{e-x}g_r(\eta))^2\right]\\
 &=s\sum_{j=1}^d\E_s\!\left[
 \ind_{\{\eta(e)=0\}}\sum_{x\in\Z^d}
      [\partial_e(g_r\circ\theta_x)(\eta)]^2\right].
 \end{aligned}
\]

Fix $j$ and put $\cA:=\cC_\eta(0)$, $\cB:=\cC_\eta(e_j)$ and
$m:=|\cA|\wedge|\cB|\wedge 2r^4$. Only configurations with
$\eta(e)=0$ enter the last sum. If $\cA=\cB$, opening $e$ leaves
all vertex sets unchanged. Otherwise only roots in $\cA\cup\cB$
can contribute, and we claim that
\begin{equation}\label{eq:mergecost}
 \sum_{x\in\Z^d}[\partial_e(g_r\circ\theta_x)(\eta)]^2
 \lesssim
 m\!\!\sum_{\substack{\cC\in\{\cA,\cB\}\\
                  |\cC|<\infty,\ |\cC|\le2r^4}}
       \bigl(1+D_r(\cC)^2\bigr)
 \qquad(\cA\ne\cB).
\end{equation}

For $r=\infty$ both clusters are almost surely finite.
If both sizes exceed $2r^4$, all terms vanish. Otherwise, relabel
the clusters so that $m=|\cA|\le|\cB|$ and put $\ell:=|\cB|$.
If $\ell>2r^4$, including $\ell=\infty$ when $r=R$, the correction
vanishes on $\cB$ and on the merged cluster. The sum is then at
most $mD_r(\cA)^2$.

Suppose now that $\ell\le2r^4$ and both clusters are finite.
Put $M:=1+D_r(\cA)+D_r(\cB)$. For $x,y\in\cA\cup\cB$, the edge $e$ gives
\[
 |b_r(y_1-x_1)|\le(\diam_{\rm ext}\cA+1+\diam_{\rm ext}\cB)\wedge r
 \le M.
\]
Thus the $m$ roots in $\cA$ contribute at most $4mM^2$.
For $x\in\cB$, splitting the new average over the two clusters gives
\[
 \begin{aligned}
 \partial_e(g_r\circ\theta_x)(\eta)
 &=\psi_r(m+\ell)\frac{m}{m+\ell}
       [\beta_x(\cA)-\beta_x(\cB)]\\
 &\quad+[\psi_r(m+\ell)-\psi_r(\ell)]\beta_x(\cB).
 \end{aligned}
\]
The cutoff difference is zero for $r=\infty$. For $r=R$ it is
bounded in absolute value by $m/R^4\le 2m/\ell$. Thus
\[
 \sum_{x\in\cB}[\partial_e(g_r\circ\theta_x)(\eta)]^2
 \le\ell\left(\frac{2Mm}{m+\ell}+\frac{2Mm}{\ell}\right)^2
 \le16mM^2.
\]
Since $M^2\le3(1+D_r(\cA)^2+D_r(\cB)^2)$, this proves~\eqref{eq:mergecost}.

Return to $\cA=\cC_\eta(0)$ and $\cB=\cC_\eta(e_j)$ without ordering
their sizes. Reflection about the midpoint of $e$ reduces
\eqref{eq:mergecost} in expectation to the term for $\cA$.
Condition on a finite $\cA$ with $|\cA|\le2r^4$. On
$\{\cA\ne\cB\}=\{e_j\notin\cA\}$, $e$ is closed and the edges
with both endpoints in $\Z^d\setminus\cA$ retain
their product law. Adding the missing edges independently with
parameter $s$ can only enlarge the cluster at $e_j$. Hence
\[
 \begin{aligned}
 \E_s[m\ind_{\{\cA\ne\cB\}}\mid\cA]
 &=\ind_{\{e_j\notin\cA\}}\sum_{k=1}^{|\cA|}
      \Pp_s(|\cB|\ge k\mid\cA)\\
 &\le\sum_{k=1}^{|\cA|}\Pp_s(|\cC_\eta(0)|\ge k)
 \lesssim \sum_{k=1}^{|\cA|} k^{-1/2}\lesssim\sqrt{|\cA|}.
 \end{aligned}
\]
For $s<\pc$ we used~\eqref{eq:cluster-tail}. At $s=q$,
$k\le|\cA|\le2R^4$, so~\eqref{eq:windowtails} applies even when
$\cB$ can be infinite. Summing over $j$ and using $2ab\le a^2+b^2$,
\[
 \begin{aligned}
 I_s(g_r)
 &\lesssim \E_s\!\left[\ind_{\{|\cC_\eta(0)|\le2r^4\}}
             \sqrt{|\cC_\eta(0)|\wedge2r^4}\,(1+D_r(\cC_\eta(0))^2)\right]\\
 &\lesssim 1+\E_s[|\cC_\eta(0)|\wedge2r^4]+\E_s[D_r(\cC_\eta(0))^4]\\
 &\lesssim
 \begin{cases}
 R^2,&s=q,\\
 (\pc-s)^{-1},&\pc/2\le s<\pc,
 \end{cases}
 \end{aligned}
\]
by~\eqref{eq:truncated} and~\eqref{eq:submoments}, respectively.
\end{proof}

Fix $\eta$ and put $D:=\diam_{\rm ext}\cC_\eta(0)\wedge R$. For $x\in\Lambda$,
\[
 \rho(x):=\min_{z\in\Z^d\setminus\Lambda}\|x-z\|_\infty
 =\min\left\{\frac{h+1}{2}-|x_1|,\,
       \frac{L+1}{2}-\max_{2\le i\le d}|x_i|\right\}.
\]
By construction,
\[
 \cC_{\theta_{-x}\eta}^\Lambda(x)
 \subseteq\cC_{\theta_{-x}\eta}(x)=\cC_\eta(0)+x.
\]
The bounds on $u_\Lambda(x,\theta_{-x}\eta)$ in \Cref{sec:trial-construction} and
$h\le R$ give
\[
 |v_\Lambda(x,\theta_{-x}\eta)|\vee |g_R(\eta)|\le D.
\]
In particular, the direct second moment estimate from~\eqref{eq:windowtails} is
\[
 \Var_q(v_R(\eta))\le\E_q[D^2]
 =\int_0^R 2t\,\Pp_q(\diam_{\rm ext}\cC_\eta(0)>t)\,\dd t
 \lesssim 1+\log R.
\]

Suppose $|\cC_\eta(0)|\le R^4$ and $\rho(x)>D+1$. Since
$\rho(x)\le(h+1)/2\le R$, we have $D<R$. Every $y\in\cC_\eta(0)$
satisfies $\|y\|_\infty\le D$, so $x+y\in\Lambda$ and
$\rho(x+y)\ge\rho(x)-\|y\|_\infty>1$. Thus $x+y$ avoids both faces,
since $\rho=1$ on $[\partial\Lambda]^-\cap\Lambda$ and $[\partial\Lambda]^+\cap\Lambda=\varnothing$.
All translated edges lie in $E_d^+(\Lambda)$ and both cutoffs are inactive, so
\[
 \cC_{\theta_{-x}\eta}^\Lambda(x)=\cC_\eta(0)+x,\qquad
 v_\Lambda(x,\theta_{-x}\eta)=\bar x_1(\cC_\eta(0)+x)-x_1=g_R(\eta).
\]
At most $\lfloor D+1\rfloor$ layers at each end of each coordinate contribute, so
\[
 \Pp_{x\sim\Lambda}(\rho(x)\le D+1)
 \le 2(D+1)\left(\frac1h+\frac{d-1}{L}\right).
\]
Averaging over $x$ in~\eqref{eq:box-average} before squaring, we get
\[
 \begin{aligned}
 |v_R(\eta)-g_R(\eta)|
 &\le 2R\ind_{\{|\cC_\eta(0)|>R^4\}}+
     2D\,\Pp_{x\sim\Lambda}(\rho(x)\le D+1)\\
 &\lesssim R\ind_{\{|\cC_\eta(0)|>R^4\}}+\frac{D(1+D)}{h}.
 \end{aligned}
\]
Since $R^2\ind_{\{|\cC_\eta(0)|>R^4\}}\le R^{-2}(|\cC_\eta(0)|\wedge R^4)$
even for an infinite cluster, \eqref{eq:truncated} yields
\begin{equation}\label{eq:trial-remainder}
 \begin{aligned}
 \|v_R-g_R\|_{L^2(\pi_q)}^2
 &\lesssim R^{-2}\E_q[|\cC_\eta(0)|\wedge R^4]
        +h^{-2}\bigl(1+\E_q[D^4]\bigr)\\
 &\lesssim R^{-2}R^2+h^{-2}(1+R^2)\lesssim1.
 \end{aligned}
\end{equation}
By \Cref{lem:merge}, $g_R\in\operatorname{Dom}(I_q)$. Applying
\eqref{eq:split-I} to $v_R$ and $g_R$ and using $q-p\ge a_0/(2R^2)$ gives
\begin{equation}\label{eq:trial-refresh}
 I_p(f)=I_p(T_{p,q}v_R)
 \le 2I_q(g_R)+\frac{2}{q-p}\|v_R-g_R\|_{L^2(\pi_q)}^2
 \lesssim R^2.
\end{equation}

\subsection{Bounds for \texorpdfstring{$J_p$}{J\_p}}\label{sec:trial-J}

For $\pc/2\le p<\pc$, the cluster $\cC_\eta(0)$ is almost surely finite.
For every $x\in\cC_\eta(0)$,
\[
 x_1+g(\theta_x\eta)
 =x_1+\bar x_1(\cC_\eta(0)-x)=\bar x_1(\cC_\eta(0))=g(\eta).
\]
Hence $J_p(g)=0$ by~\eqref{eq:intro-J}. Taking $s=p$ in \Cref{lem:merge}
gives $I_p(g)\lesssim(\pc-p)^{-1}$, proving~\eqref{eq:bary-upper}.

In the critical window, \eqref{eq:transportJ} and~\eqref{eq:trial-function} give
\begin{equation}\label{eq:trial-walk}
 J_p(f)=J_p(T_{p,q}v_R)\le\frac pq J_q(v_R).
\end{equation}

\begin{lemma}\label{lem:box-average}
For $q$ and $v_R(\eta)$ as in \Cref{sec:trial-construction},
$J_q(v_R)\lesssim R^{-6}$.
\end{lemma}
\begin{proof}
For $1\le i\le d$ and $x\in\Lambda$, set
\[
 \begin{aligned}
 \nabla_i u_\Lambda(x,\eta)&:=u_\Lambda(x+e_i,\eta)-u_\Lambda(x,\eta),\\
 r_i(\eta)&:=\E_{y\sim\Lambda}[v_\Lambda(y,\theta_{e_i-y}\eta)]
 -\E_{y\sim(\Lambda+e_i)}[v_\Lambda(y,\theta_{e_i-y}\eta)].
 \end{aligned}
\]
Using $\theta_{-y}(\theta_{e_i}\eta)=\theta_{e_i-y}\eta$ in~\eqref{eq:box-average}
and $y=x+e_i$ in the second average gives
\[
 \ind_{\{i=1\}}+v_R(\theta_{e_i}\eta)-v_R(\eta)
 =\E_{x\sim\Lambda}[\nabla_i u_\Lambda(x,\theta_{-x}\eta)]
 +r_i(\eta).
\]
For $i=1$ only $[\partial\Lambda]^-\cap\Lambda$ and $[\partial\Lambda]^+$
remain after cancellation, with $v_\Lambda(y,\theta_{e_1-y}\eta)=0$.
For $i>1$ the layers $y_i=-(L-1)/2$ and $y_i=(L+1)/2$ each have
$|\Lambda|/L$ sites. Since $|v_\Lambda(y,\theta_{e_i-y}\eta)|\le h$,
\[
 r_1(\eta)=0,\qquad |r_i(\eta)|\le 2h/L\quad(2\le i\le d).
\]
By the second expression in~\eqref{eq:intro-J}, $(a+b)^2\le2a^2+2b^2$ and Jensen's inequality,
\[
 \begin{aligned}
 dJ_q(v_R)
 &=\E_q\sum_{i=1}^d\eta(\{0,e_i\})
 \bigl[\E_{x\sim\Lambda}[\nabla_i u_\Lambda(x,\theta_{-x}\eta)]
       +r_i(\eta)\bigr]^2\\
 &\le 2\E_{x\sim\Lambda}\E_q\sum_{i=1}^d
 \eta(\{0,e_i\})[\nabla_i u_\Lambda(x,\theta_{-x}\eta)]^2
 +8(d-1)\frac{h^2}{L^2}.
 \end{aligned}
\]
For fixed $x$, $\theta_{-x}\eta$ has law $\Pp_q$ and
$(\theta_{-x}\eta)(\{x,x+e_i\})=\eta(\{0,e_i\})$. Thus
\[
 \begin{aligned}
 &\E_{x\sim\Lambda}\E_q\sum_{i=1}^d
 \eta(\{0,e_i\})[\nabla_i u_\Lambda(x,\theta_{-x}\eta)]^2\\
 &\quad=\frac1{|\Lambda|}\E_q\sum_{x\in\Lambda}\sum_{i=1}^d
 \eta(\{x,x+e_i\})[\nabla_i u_\Lambda(x,\eta)]^2
 =a(\Lambda,q),
 \end{aligned}
\]
where the sum over $(x,i)$ counts each edge of $E_d^+(\Lambda)$ once
and $u_\Lambda(\cdot,\eta)$ minimizes~\eqref{eq:box-minimum}. Consequently,
\begin{equation}\label{eq:box-average-energy}
 dJ_q(v_R)\le 2a(\Lambda,q)+8(d-1)\frac{h^2}{L^2}.
\end{equation}
Since $L=h^4$, \Cref{prop:box-energy}\ref{item:rectangle} gives
$J_q(v_R)\lesssim h^{-6}+h^2/L^2\lesssim R^{-6}$.
\end{proof}

Combining~\eqref{eq:trial-walk} with \Cref{lem:box-average} yields
$J_p(f)\lesssim R^{-6}$. Together with~\eqref{eq:trial-refresh},
this proves~\eqref{eq:intro-upper}.

\section*{Acknowledgments}

Junchi Zuo and Yuval Peres are supported by the National Natural Science
Foundation of China under Grant Number W2531011.

\section*{AI disclosure}

The authors proposed the original idea for this work and then developed
the proof techniques through interactions with AI. They take full
responsibility for the content of this paper.

\hypersetup{urlcolor=black}
\end{document}